\documentclass[a4paper,oneside,reqno]{amsart}
\usepackage[top=28mm,bottom=28mm,left=28mm,right=28mm]{geometry}

\usepackage{mathtools,amssymb}
\usepackage[shortlabels]{enumitem}
\usepackage{tikz-cd}

\usepackage[
 bookmarksnumbered=true,
 colorlinks=true,
 allcolors=blue,
 pdftitle={Metabelian geometry of hyperbolic curves I},
 pdfauthor={Naganori Yamaguchi}
]{hyperref}

\usepackage[
 backend=biber,
 style=alphabetic,
 sorting=nyvt,
 doi=false,
 isbn=false,
 url=false
]{biblatex}
\numberwithin{equation}{section}
\theoremstyle{plain}
\newtheorem{theorem}{Theorem}[section]
\newtheorem{proposition}[theorem]{Proposition}
\newtheorem{lemma}[theorem]{Lemma}
\newtheorem{corollary}[theorem]{Corollary}
\newtheorem{Itheorem}{Theorem}

\theoremstyle{definition}
\newtheorem{definition}[theorem]{Definition}
\newtheorem{remark}[theorem]{Remark}

\newcommand{\ab}{\mathrm{ab}}
\newcommand{\cpt}{\mathrm{cpt}}
\newcommand{\et}{\mathrm{\acute{e}t}}
\newcommand{\Fr}{\mathrm{Fr}}
\newcommand{\AbAb}[2][]{\ab#2\!-\!\ab#1}
\DeclareMathOperator{\Aut}{Aut}
\DeclareMathOperator{\Inn}{Inn}
\DeclareMathOperator{\Int}{Int}
\DeclareMathOperator{\spmap}{sp}

\title[Metabelian geometry~I]{Metabelian geometry of hyperbolic curves~I}
\author[N.~Yamaguchi]{Naganori~Yamaguchi}
\address{Tokyo Denki University, 5 Senju-Asahi-cho, Adachi-ku, Tokyo 120-8551, Japan}
\email{n.yamaguchi@mail.dendai.ac.jp}
\date{December 4, 2026}
\subjclass[2020]{Primary 14H30; Secondary 11G20, 14G15, 20E18}
\keywords{anabelian geometry, metabelian geometry, Grothendieck conjecture, tame fundamental group, specialization}

\begin{document}

\begin{abstract}
	We show that the geometrically metabelian fundamental group determines a hyperbolic curve over a field finitely generated over $\mathbb Q$, excluding once-punctured curves of genus one.
	The curve isomorphism is uniquely determined by the induced isomorphism on geometric abelianizations.
	We give a counterexample in the excluded case and prove the three-step solvable version for all hyperbolic curves.
	For hyperbolic curves of genus zero and every prime $\ell$, we prove the geometrically pro-$\ell$ metabelian Grothendieck conjecture in its isomorphism form.
\end{abstract}

\maketitle
\tableofcontents

\section*{Introduction}

Let $k$ be a field finitely generated over $\mathbb Q$, and write $G_k$ for its absolute Galois group.
We study the reconstruction of hyperbolic curves over $k$ from quotients of their \'etale fundamental groups with metabelian geometric kernel.
Write $(g,r)$ for the type of a curve, where $g$ is the genus of its smooth compactification and $r$ is the number of geometric cusps.
Write $\pi_1^{\et}(X_{\bar k})^{\mathrm{meta}}$ for the maximal metabelian quotient of the geometric fundamental group and $\pi_1^{\et}(X)^{(\mathrm{meta})}$ for the quotient of $\pi_1^{\et}(X)$ over $G_k$ with this geometric kernel.
In this paper, we prove the following theorem.

\begin{Itheorem}[{Theorem~\ref{thm:charzero}}]\label{thm:A}
	Let $X_1,X_2$ be hyperbolic curves over a field $k$ finitely generated over $\mathbb Q$.
	Assume that $X_1$ is not of type $(1,1)$.
	Then for every $G_k$-isomorphism
	\begin{equation*}
		\Phi:\pi_1^{\et}(X_1)^{(\mathrm{meta})}
		\xrightarrow{\sim} \pi_1^{\et}(X_2)^{(\mathrm{meta})}
	\end{equation*}
	there exists a unique $k$-isomorphism $\alpha:X_1\xrightarrow{\sim}X_2$ such that the isomorphism $\alpha_*:\pi_1^{\et}(X_{1,\bar k})^{\ab}\xrightarrow{\sim}\pi_1^{\et}(X_{2,\bar k})^{\ab}$ induced by $\alpha$ coincides with the isomorphism induced by $\Phi$.
\end{Itheorem}

Theorem~\ref{thm:charzero} proves a more general statement in which the commutator subgroup of the geometric metabelian quotient is replaced by its maximal pro-$\Sigma$ quotient for any nonempty set of primes $\Sigma$.
Remark~\ref{thm:counterexample-body} gives an explicit counterexample in type $(1,1)$.
For the geometrically three-step solvable quotient, the conclusion of Theorem~\ref{thm:A} holds for every hyperbolic curve (Proposition~\ref{prop:three-step-body}).

For curves of genus zero, we also determine the given fundamental-group isomorphism up to geometric conjugation, using only one prime $\ell$.
Write $\pi_1^{\et}(X_{\bar k})^{\mathrm{meta},\ell}$ for the maximal metabelian pro-$\ell$ quotient of $\pi_1^{\et}(X_{\bar k})$, and $\pi_1^{\et}(X)^{(\mathrm{meta},\ell)}$ for the quotient over $G_k$ with this geometric kernel.
The following is the second main theorem of this paper.

\begin{Itheorem}[{Theorem~\ref{pell:main}}]\label{thm:B}
	Let $X_1,X_2$ be hyperbolic curves of genus zero over a field $k$ finitely generated over $\mathbb Q$, and let $\ell$ be a prime.
	Then the natural map
	\begin{equation*}
		\operatorname{Isom}_k(X_1,X_2)
		\longrightarrow
		\operatorname{Isom}_{G_k}\bigl(
		    \pi_1^{\et}(X_1)^{(\mathrm{meta},\ell)},
		    \pi_1^{\et}(X_2)^{(\mathrm{meta},\ell)}
		\bigr)
		\big/\Inn\bigl(\pi_1^{\et}(X_{2,\bar k})^{\mathrm{meta},\ell}\bigr)
	\end{equation*}
	is bijective.
	Here the group of geometric inner automorphisms acts by postcomposition.
\end{Itheorem}

As a consequence, $\operatorname{Out}(F^{\mathrm{meta}})$ is slim for every free pro-$\ell$ group $F$ of finite rank at least two (Corollary~\ref{cor:out-meta-slim}).

\subsection*{Previous results}

Grothendieck proposed reconstructing hyperbolic curves from their \'etale fundamental groups over the absolute Galois group \cite{MR1483108}.
Nakamura obtained early results on the weak form in genera zero and one \cite[Introduction]{MR1478817}.
Tamagawa proved the conjecture for affine hyperbolic curves over fields finitely generated over $\mathbb Q$ and over finite fields \cite[Theorems~(0.3) and~(0.5)]{MR1478817}.
Mochizuki treated proper curves over number fields \cite[Theorem~A]{MR1432110} and proved the corresponding result for dominant morphisms over sub-$p$-adic fields \cite[Theorem~16.5 and the following remark]{MR1720187}.

For metabelian quotients, Nakamura treated four-punctured projective lines with rational cusps over number fields satisfying additional hypotheses \cite[Theorem~A]{MR1040998}.
Over sub-$\ell$-adic fields, Mochizuki's pro-$\ell$ five-step solvable result constructs morphisms compatible with the given homomorphism on geometric metabelian quotients up to geometric conjugation \cite[Theorem~18.1]{MR1720187}.
The author proved the weak form of the three-step solvable Grothendieck conjecture for curves of genus zero using all primes different from the characteristic \cite[Theorem~2.4.1]{MR4578639}, and its five-step solvable version for affine hyperbolic curves, with four steps sufficient when $r\ge3$ and $(g,r)\notin\{(0,3),(0,4)\}$ \cite[Theorem~4.12]{MR4745885}.
In positive characteristic, these results require Frobenius twists and suitable non-isotriviality assumptions.
Over $k$, the author's metabelian result for genus-zero curves with $r\ge5$ realizes the given isomorphism on geometrically abelian quotients up to geometric conjugation \cite[Theorem~6.3]{yamaguchi2024refinedversiongeometricallymstep}; type $(0,3)$ is treated at the level of curve isomorphism classes \cite[Proposition~6.6]{yamaguchi2024refinedversiongeometricallymstep}.
Chen and Deligne constructed nonisomorphic elliptic curves whose punctured curves have isomorphic outer Galois actions on geometric metabelian fundamental groups \cite[Theorem~3.7]{ChenDeligne2026}.

Related solvable versions of the Neukirch--Uchida theorem for number fields were studied by Sa\"idi--Tamagawa \cite{MR4460166} and Tachihara--Tsujimura \cite{TachiharaTsujimura2026}.
Hyeon proved an analogue for mixed-characteristic local fields equipped with their ramification filtrations \cite{MR5005799}.
Ozaki reconstructs a number field $k$ from $\operatorname{Gal}(L/k)$, where $L$ is the maximal unramified extension of $k(\mu_\infty)$ \cite{ozaki2025numberfieldanaloguegrothendieck}.

\subsection*{Outline of the proof}

For Theorem~\ref{thm:A}, we first recover point-theoretic sections over finite fields from rational-point counts on finite geometrically abelian covers (Proposition~\ref{prop:point-sections}).
Class field theory then recovers the Abel--Jacobi image (Proposition~\ref{prop:abel-jacobi-image}), from which the theorem of Castle--Dan-Cohen--Hasson reconstructs the curve up to an automorphism of the algebraic closure of the constant field \cite[Proposition~3.22]{CastleDanCohenHasson2026}.
In characteristic zero, we specialize at a closed point with prime residue field (Corollary~\ref{thm:specialization}).
The resulting curve isomorphism lifts through the scheme of isomorphisms; comparison on a suitable finite quotient of the geometric abelianization and uniqueness then give the required isomorphism over $k$ (Theorem~\ref{thm:charzero}).

For Theorem~\ref{thm:B}, we first reconstruct cusp inertia groups by cyclotomic type and normal terminality (Proposition~\ref{pell:peripheral}).
After normalizing three corresponding cusps, Kummer theory on a cyclic cover determines the remaining cusps, following Nakamura \cite[proof of Proposition~(4.3)]{MR1072981}; the product over roots of unity in \cite[proof of Theorem~3.1, Claim~3.1.A]{TsujimuraTripod} determines the scalar on inertia.
Proposition~\ref{pell:abelian-faithfulness} then identifies the induced fundamental-group isomorphism with the given one up to geometric conjugation.

\section{Geometric metabelian quotients of fundamental groups}
\label{sec:curves}

In this section we define the geometric quotients used in this paper.
From these quotients we recover the types of a hyperbolic curve and its finite geometrically abelian covers.
All morphisms between profinite groups are assumed to be continuous, and all commutator subgroups are closed.
A \emph{formation} $\mathcal F$ is a nonempty class of finite groups closed under isomorphisms, quotients, and finite subdirect products \cite[pp.~19--20, conditions~(C2) and~(C4)]{MR2599132}.
For a profinite group $G$, put $G'=[G,G]$, $G''=[G',G']$, and $G^{\mathrm{meta}}=G/G''$.
For a nonempty set $\Sigma$ of primes, write $G^\Sigma$ for its maximal pro-$\Sigma$ quotient, and $G^\ell$ when $\Sigma=\{\ell\}$.
Thus $(G^\ell)^{\ab}$ is the maximal abelian pro-$\ell$ quotient of $G$.

Let $\Sigma\subseteq\tilde{\Sigma}$ be nonempty sets of primes, and denote by $\mathfrak C_{\Sigma,\tilde{\Sigma}}$ the class of finite groups $G$ such that $G'$ is an abelian $\Sigma$-group and $G^{\ab}$ is a $\tilde{\Sigma}$-group.
Since $\Sigma\subseteq\tilde{\Sigma}$, these conditions mean that $G$ is a $\tilde{\Sigma}$-group and $G'$ is an abelian $\Sigma$-group.
This class is closed under subgroups, quotients, and finite products, and hence is a formation closed under taking subgroups.
We denote the maximal pro-$\mathfrak{C}_{\Sigma,\tilde{\Sigma}}$ quotient of $G$ by $G^{\AbAb[\tilde{\Sigma}]{\Sigma}}$.
Then the natural morphism $G^{\AbAb[\tilde{\Sigma}]{\Sigma}}\twoheadrightarrow (G^{\ab})^{\tilde{\Sigma}}$ is the abelianization morphism and fits into the exact sequence
\begin{equation}\label{eq:SigmaAbAb-exact}
	1\to\bigl(((G^{\tilde{\Sigma}})')^{\ab}\bigr)^\Sigma
	\to G^{\AbAb[\tilde{\Sigma}]{\Sigma}}
	\to(G^{\ab})^{\tilde{\Sigma}}\to1.
\end{equation}
When $\tilde{\Sigma}$ is the set of all primes, we write $G^{\AbAb{\Sigma}}$.
If $\Sigma$ is also the set of all primes, then $G^{\AbAb[\tilde{\Sigma}]{\Sigma}}=G^{\mathrm{meta}}$.

\begin{lemma}\label{lem:trueSigma}
	Let $\Sigma\subseteq\tilde{\Sigma}$ be nonempty sets of primes, and let $H$ be a closed normal subgroup of a profinite group $G$ such that $G/H$ is an abelian pro-$\tilde{\Sigma}$ group.
	Let $\overline H$ be the image of $H$ in $G^{\AbAb[\tilde{\Sigma}]{\Sigma}}$.
	Then the projection $H\to\overline H$ induces a natural $G/H$-equivariant isomorphism
	\begin{equation*}
		(H^{\ab})^\Sigma\xrightarrow{\sim}(\overline H^{\ab})^\Sigma.
	\end{equation*}
\end{lemma}
\begin{proof}
	The kernel of $H\to(H^{\ab})^\Sigma$ is normal in $G$ since it is characteristic in $H$.
	Thus we have an exact sequence
	\begin{equation*}
		1 \to (H^{\ab})^\Sigma
		\to G/\ker\bigl(H\to(H^{\ab})^\Sigma\bigr)
		\to G/H \to 1.
	\end{equation*}
	Every finite quotient of the middle group belongs to $\mathfrak C_{\Sigma,\tilde{\Sigma}}$.
	Thus the projection $G\to G/\ker\bigl(H\to(H^{\ab})^\Sigma\bigr)$ factors through $G^{\AbAb[\tilde{\Sigma}]{\Sigma}}$.
	Restricting to $H$ and taking pro-$\Sigma$ abelianizations gives
	\begin{equation*}
		(H^{\ab})^\Sigma\twoheadrightarrow(\overline H^{\ab})^\Sigma
		\longrightarrow(H^{\ab})^\Sigma
	\end{equation*}
	with composite the identity.
	Thus the surjection $(H^{\ab})^\Sigma\to(\overline H^{\ab})^\Sigma$ is an isomorphism.
	Conjugation by $G$ makes it $G/H$-equivariant.
\end{proof}

Let $k$ be a perfect field with algebraic closure $\bar k$.
Let $X^{\cpt}$ be a geometrically connected smooth proper curve over $k$ of genus $g$, and let $D$ be a closed subscheme of $X^{\cpt}$ that is finite \'etale of degree $r$ over $k$.
We call $(g,r)$ the \emph{type} of $X=X^{\cpt}\setminus D$.
We say that $X$ is \emph{hyperbolic} if $2-2g-r<0$.
Write
\[
	\Pi_X=\pi_1^{\mathrm{tame}}(X,\ast),
	\qquad \Delta_X=\pi_1^{\mathrm{tame}}(X_{\bar k},\ast)
\]
for its tame fundamental group and its geometric tame fundamental group, respectively.
We omit the base points from the notation.
These groups fit into the homotopy exact sequence \cite[equation~(1-1), p.~141]{MR1478817}
\begin{equation*}
	1\to\Delta_X\to\Pi_X\to G_k\to1.
\end{equation*}
For any formation $\mathcal{F}$, replacing $\Delta_X$ by its maximal pro-$\mathcal{F}$ quotient $\Delta_X^{\mathcal F}$ gives the exact sequence
\begin{equation*}
	1\to\Delta_X^{\mathcal F}\to\Pi_X^{(\mathcal F)}\to G_k\to1.
\end{equation*}
Here $\Pi_X^{(\mathcal F)}\coloneq\Pi_X/\ker(\Delta_X\to\Delta_X^{\mathcal F})$.
For the abelian and pro-$\ell$ abelian geometric quotients we obtain
\begin{equation*}
	\Pi_X^{(\ab)}=\Pi_X/\Delta_X',
	\qquad \Pi_X^{(\ell,\ab)}=\Pi_X/\ker\bigl(\Delta_X\to(\Delta_X^\ell)^{\ab}\bigr)
\end{equation*}
for each prime $\ell$.
Given a $G_k$-isomorphism $\Phi:\Pi_{X_1}^{(\mathcal F)}\xrightarrow{\sim}\Pi_{X_2}^{(\mathcal F)}$, write $\Phi_\Delta$ for its restriction to the geometric kernels.
For a finite extension $L/k$, write $\Phi_L$ for its restriction to the inverse images of $G_L$.
The following proposition allows different sets of primes in the two abelian quotients.

\begin{proposition}\label{thm:centerfree}
	Let $X$ be a hyperbolic curve over an algebraically closed field $k$.
	Let $\Sigma\subseteq\tilde{\Sigma}$ be nonempty sets of primes, and assume that $\Sigma$ contains a prime different from $\operatorname{char}(k)$.
	Then $\Delta_X^{\AbAb[\tilde{\Sigma}]{\Sigma}}$ is torsion-free and center-free.
\end{proposition}

\begin{proof}
	By the exact sequence~\eqref{eq:SigmaAbAb-exact}, the commutator subgroup $(\Delta_X^{\AbAb[\tilde{\Sigma}]{\Sigma}})'$ is the pro-$\Sigma$ direct factor of the commutator subgroup $((\Delta_X^{\tilde{\Sigma}})^{\mathrm{meta}})'$.
	The group $(\Delta_X^{\tilde{\Sigma}})^{\mathrm{meta}}$ is torsion-free and center-free by \cite[Theorem~2.9]{yamaguchi2026centerfreenessfinitestepsolvablegroups}.
	Hence $(\Delta_X^{\AbAb[\tilde{\Sigma}]{\Sigma}})'$ is torsion-free.
	The abelianization of $\Delta_X^{\AbAb[\tilde{\Sigma}]{\Sigma}}$ is $(\Delta_X^{\ab})^{\tilde{\Sigma}}$, which is torsion-free by \cite[Proposition~2.8]{yamaguchi2026centerfreenessfinitestepsolvablegroups}.
	Thus $\Delta_X^{\AbAb[\tilde{\Sigma}]{\Sigma}}$ is torsion-free.

	To prove center-freeness, let $z$ be a central element and choose $\ell\in\Sigma$ different from $\operatorname{char}(k)$.
	For every finite abelian $\tilde{\Sigma}$-cover $V\to X$, Lemma~\ref{lem:trueSigma} shows that the image of $z$ in $\operatorname{Gal}(V/X)$ acts trivially on $(\Delta_V^\ell)^{\ab}$.
	The dual representation on $H^1_{\et}(V,\mathbb Q_\ell)$ is faithful by \cite[Lemma~2.7]{yamaguchi2026centerfreenessfinitestepsolvablegroups}.
	Thus $z$ maps trivially to every finite quotient of $(\Delta_X^{\ab})^{\tilde{\Sigma}}$ and lies in the commutator subgroup.
	The inclusion of the pro-$\Sigma$ direct factor into $((\Delta_X^{\tilde{\Sigma}})^{\mathrm{meta}})'$ commutes with conjugation by $\Delta_X$.
	Thus the image of $z$ belongs to the trivial center of $(\Delta_X^{\tilde{\Sigma}})^{\mathrm{meta}}$.
	Hence $z=1$.
\end{proof}

For a geometric Galois cover of $X_{\bar k}$ with group $Q$ and a point $\tilde s$ above $s\in D(\bar k)$ on its compactification, write
\begin{equation*}
	I_{\tilde s,Q}=\{\gamma\in Q\mid\gamma\tilde s=\tilde s\}
\end{equation*}
for the inertia group at $\tilde s$.
On a projective limit of finite covers we use $\tilde s$ for a compatible family of points above $s$.
If $H\subseteq Q$ is a closed subgroup, the inertia group for the cover with group $H$ is $I_{\tilde s,H}=I_{\tilde s,Q}\cap H$.
If $H$ is normal and $t$ is the image of $\tilde s$ on the quotient cover, then $I_{t,Q/H}$ is the image of $I_{\tilde s,Q}$ in $Q/H$.
The inertia groups above $s$ are conjugate in $Q$, so when $Q$ is abelian we write $I_{s,Q}$ for their common value.
For an abelian Galois cover $p:V\to X_{\bar k}$ with group $Q$, the transitive action on the fiber above $s$ gives a bijection
\begin{equation}\label{eq:abelian-cusp-fiber}
	Q/I_{s,Q}\xrightarrow{\sim}(p^{\cpt})^{-1}(s)(\bar k),
	\qquad \gamma I_{s,Q}\longmapsto\gamma\tilde s.
\end{equation}
Here $p^{\cpt}$ is the map of compactifications.
The same description holds on a projective limit of such covers.

Let $\ell$ be a prime different from $\operatorname{char}(k)$, and write $e_s$ for the basis vector at $s$ in $\mathbb Z_\ell[D(\bar k)]$.
We have the exact sequence of $G_k$-modules \cite[Remark~(1.3), equations~(1-3) and~(1-4)]{MR1478817}
\begin{equation}\label{eq:boundary-tate}
	0\to
	\left(
	    \mathbb{Z}_\ell[D(\bar k)]/
	    \mathbb{Z}_\ell\sum_{s\in D(\bar k)}e_s
	\right)(1)
	\to(\Delta_X^\ell)^{\ab}
	\to T_\ell\operatorname{Jac}(X^{\cpt})\to0.
\end{equation}
The injection into $(\Delta_X^\ell)^{\ab}$ in the exact sequence~\eqref{eq:boundary-tate} sends $e_s\otimes\mathbb Z_\ell(1)$ onto $I_{s,(\Delta_X^\ell)^{\ab}}$.
For $r=1$ this inertia group is trivial.
Thus a finite geometric abelian $\ell$-cover with group $Q$ extends to an \'etale cover of the compactification, and the fiber~\eqref{eq:abelian-cusp-fiber} over the unique cusp has $|Q|$ points.
We write
\begin{equation*}
	W_{-2}^{\ell}(X)
	=\ker\bigl((\Delta_X^\ell)^{\ab}\to T_\ell\operatorname{Jac}(X^{\cpt})\bigr)
	=\sum_{s\in D(\bar k)} I_{s,(\Delta_X^\ell)^{\ab}}
\end{equation*}
for the \emph{weight $-2$ part}.
Let $\chi_\ell:G_k\to\mathbb Z_\ell^\times$ be the cyclotomic character.
If a finite extension $L/k$ splits $D$, then $G_L$ acts on $W_{-2}^{\ell}(X)$ by $\chi_\ell|_{G_L}$.
When $k$ is finitely generated over its prime field, the weights in \cite[Lemma~1.2]{MR4745885} imply that an element $v\in(\Delta_X^\ell)^{\ab}$ belongs to $W_{-2}^{\ell}(X)$ if and only if there is a finite extension $L/k$ such that
\begin{equation}\label{eq:cyclotomic-cusp-classes}
	\sigma v=\chi_\ell(\sigma)v\qquad(\sigma\in G_L).
\end{equation}
By this cyclotomic criterion, every $G_k$-equivariant isomorphism of geometric pro-$\ell$ abelianizations preserves the weight $-2$ part, and, for $X$ of type $(g,r)$, the exact sequence~\eqref{eq:boundary-tate} gives
\begin{equation}\label{eq:type-ranks}
	\operatorname{rank}_{\mathbb Z_\ell}W_{-2}^{\ell}(X)=\max(r-1,0),
	\qquad \operatorname{rank}_{\mathbb Z_\ell}T_\ell\operatorname{Jac}(X^{\cpt})=2g.
\end{equation}

\begin{proposition}\label{prop:type-abelian}
	Let $k$ be a perfect field finitely generated over its prime field, let $X_1,X_2$ be smooth curves over $k$, and let $\Sigma\subseteq\tilde{\Sigma}$ be nonempty sets of primes.
	Let
	\begin{equation*}
		\Phi:\Pi_{X_1}^{(\AbAb[\tilde{\Sigma}]{\Sigma})}
		\xrightarrow{\sim} \Pi_{X_2}^{(\AbAb[\tilde{\Sigma}]{\Sigma})}
	\end{equation*}
	be a $G_k$-isomorphism.
	Let $V_1\to X_1$ be a geometrically connected finite tame cover such that $V_{1,\bar k}\to X_{1,\bar k}$ is Galois with an abelian $\tilde{\Sigma}$-group, and let $V_2\to X_2$ correspond under $\Phi$ to the image of $\Pi_{V_1}$.
	Then the following hold.
	\begin{enumerate}[(1)]
		\item For every $\ell\in\Sigma$, restriction of $\Phi$ to the corresponding open subgroups induces the upper $G_k$-isomorphism in the commutative diagram
		\begin{equation*}
			\begin{tikzcd}
				\Pi_{V_1}^{(\ell,\ab)} \arrow[r,"\sim"] \arrow[d] &
				\Pi_{V_2}^{(\ell,\ab)} \arrow[d] \\
				\Pi_{X_1}^{(\ell,\ab)} \arrow[r,"\sim"'] &
				\Pi_{X_2}^{(\ell,\ab)}.
			\end{tikzcd}
		\end{equation*}
		Here the vertical morphisms are induced by the covers, and the lower isomorphism is induced by $\Phi$.
		On the geometric kernels $(\Delta_{V_i}^\ell)^{\ab}$, these isomorphisms respect the actions of $\operatorname{Gal}(V_{i,\bar k}/X_{i,\bar k})$, identified via $\Phi_\Delta$.
		The construction is compatible with inclusions of corresponding open subgroups.
		\item If $\Sigma$ contains a prime different from $\operatorname{char}(k)$ and either base curve is hyperbolic, then $X_1$ and $X_2$ have the same type, as do $V_1$ and $V_2$.
	\end{enumerate}
\end{proposition}
\begin{proof}
	\noindent(1) Write $\overline{\Delta}_{V_i}$ for the image of $\Delta_{V_i}$ in $\Delta_{X_i}^{\AbAb[\tilde{\Sigma}]{\Sigma}}$.
	By Lemma~\ref{lem:trueSigma}, the projection $\Delta_{V_i}\to\overline{\Delta}_{V_i}$ induces $(\Delta_{V_i}^\ell)^{\ab}\xrightarrow{\sim}(\overline{\Delta}_{V_i}^\ell)^{\ab}$ for every $\ell\in\Sigma$.
	Thus the quotient of the image of $\Pi_{V_i}$ by the kernel of $\overline{\Delta}_{V_i}\to(\overline{\Delta}_{V_i}^\ell)^{\ab}$ is $\Pi_{V_i}^{(\ell,\ab)}$.
	The restriction of $\Phi$ to the images of $\Pi_{V_i}$ induces the asserted isomorphism.
	On the geometric kernels $(\Delta_{V_i}^\ell)^{\ab}$ this isomorphism is compatible with the conjugation actions of $\operatorname{Gal}(V_{i,\bar k}/X_{i,\bar k})$.
	It is also compatible with inclusions of corresponding open subgroups.

	\noindent(2) Choose $\ell\in\Sigma$ different from $\operatorname{char}(k)$ and write $(g_i,r_i)$ for the type of $X_i$.
	For $V_i=X_i$, the rank formulas~\eqref{eq:type-ranks} give $g_1=g_2$ and $\max(r_1-1,0)=\max(r_2-1,0)$.
	If either $r_i\ge2$, these equalities give $r_1=r_2$.
	Thus we may assume that $r_1,r_2\le1$.
	Since at least one curve is hyperbolic, their common genus is positive.
	The type is geometric, so after a finite extension of $k$ we may assume that the geometric cover with group $(\Delta_{X_1}^\ell)^{\ab}/\ell$ descends to $k$.
	Under $\Phi$ its arithmetic subgroup corresponds to a cover of $X_2$ with geometric quotient $(\Delta_{X_2}^\ell)^{\ab}/\ell$.
	For $r_i=0$ the cover is proper.
	For $r_i=1$ the fiber~\eqref{eq:abelian-cusp-fiber} above the unique cusp has $\ell^{2g_i}$ points, the degree of the cover.
	The first rank formula in~\eqref{eq:type-ranks} gives weight $-2$ ranks $0$ and $\ell^{2g_i}-1>0$, respectively.
	The isomorphism on geometric pro-$\ell$ abelianizations preserves the weight $-2$ part, so the two base curves are either both proper or both once-punctured.
	This proves that $X_1$ and $X_2$ have the same type if either is hyperbolic.
	In that case the covers $V_1$ and $V_2$ are either both proper or both affine, since $V_i$ is proper if and only if $X_i$ is proper.
	The rank formulas~\eqref{eq:type-ranks} for $V_1$ and $V_2$ now give equality of their genera and of their numbers of cusps.
\end{proof}

\section{Reconstruction over finite fields}
\label{sec:realization}

In this section, we first reconstruct the conjugacy classes of sections induced by rational points (Proposition~\ref{prop:point-sections}).
Class field theory identifies their differences with divisor classes in the generalized Jacobian and hence recovers the Abel--Jacobi image (Proposition~\ref{prop:abel-jacobi-image}).
We then apply the theorem of Castle--Dan-Cohen--Hasson to prove the main theorem over finite fields (Theorem~\ref{prop:finite-field}).

Let $p$ be a prime and fix an algebraic closure $\overline{\mathbb F}_p$ of $\mathbb F_p$.
We take $\mathbb F_q$ and its finite extensions in $\overline{\mathbb F}_p$, where $q$ is a power of $p$.
Write $\Fr_q$ for the arithmetic Frobenius in $G_{\mathbb F_q}$.
Throughout Sections~\ref{sec:realization}--\ref{sec:charzero}, we take $\tilde{\Sigma}$ to be the set of all primes.

\begin{definition}\label{def:point-sections}
	Let $X$ be a smooth curve over $\mathbb F_q$ and let $\mathrm{pr}:\Pi_X^{(\ab)}\to G_{\mathbb F_q}$ be the projection.
	A \emph{section} is a morphism $s:G_{\mathbb F_q}\to\Pi_X^{(\ab)}$ such that $\mathrm{pr}\circ s=\mathrm{id}$.
	We write
	\begin{equation*}
		\operatorname{Sec}_X(\mathbb F_q)
		=\{s:G_{\mathbb F_q}\to\Pi_X^{(\ab)}\mid
		    \mathrm{pr}\circ s=\mathrm{id}\}\big/\Delta_X^{\ab}
	\end{equation*}
	for the set of conjugacy classes under $\Delta_X^{\ab}$, and write $[s]$ for the class of $s$.
	For $P\in X(\mathbb F_q)$, let $s_P$ be a section induced by $P$.
	Define
	\begin{equation*}
		\kappa_{X,q}:X(\mathbb F_q)\longrightarrow
		\operatorname{Sec}_X(\mathbb F_q),
		\qquad P\longmapsto[s_P],
	\end{equation*}
	and put $\operatorname{Sec}^{\mathrm{pt}}_X(\mathbb F_q)=\operatorname{im}(\kappa_{X,q})$.
	A section $s$ is called \emph{point-theoretic} if $[s]\in\operatorname{Sec}^{\mathrm{pt}}_X(\mathbb F_q)$.
\end{definition}

If $X$ is hyperbolic, the map $\kappa_{X,q}$ is injective by \cite[Lemma~2.4, (a)$\Leftrightarrow$(b)]{MR4745885}, and hence gives a bijection $X(\mathbb F_q)\xrightarrow{\sim}\operatorname{Sec}^{\mathrm{pt}}_X(\mathbb F_q)$.

\begin{remark}\label{rem:section-functoriality}
	Over $\mathbb F_{q^n}$ we use the same notation with $q$ replaced by $q^n$; thus the sections take values in $\Pi_{X_{\mathbb F_{q^n}}}^{(\ab)}$.
	For $n\mid m$, restriction gives a map
	\begin{equation*}
		\operatorname{res}_{m/n}:\operatorname{Sec}_X(\mathbb F_{q^n})
		\longrightarrow\operatorname{Sec}_X(\mathbb F_{q^m}),
		\qquad [s]\longmapsto[s|_{G_{\mathbb F_{q^m}}}].
	\end{equation*}
	For $\gamma\in G_{\mathbb F_q}$, choose a lift $\tilde\gamma\in\Pi_X^{(\ab)}$ and set $\gamma[s]=[\operatorname{Int}(\tilde\gamma)\circ s]$.
	Since $G_{\mathbb F_q}$ is abelian, this defines an action on $\operatorname{Sec}_X(\mathbb F_{q^n})$ independent of the lift.
	For $\gamma\in G_{\mathbb F_{q^n}}$ we may choose $\tilde\gamma=s(\gamma)$, so the action factors through $\operatorname{Gal}(\mathbb F_{q^n}/\mathbb F_q)$.
	The maps $\kappa_{X,q^n}$ are $G_{\mathbb F_q}$-equivariant, and the following diagram commutes for $n\mid m$.
	\begin{equation*}
		\begin{tikzcd}[column sep=large]
			X(\mathbb F_{q^n}) \arrow[r,hook] \arrow[d,"\kappa_{X,q^n}"'] &
			X(\mathbb F_{q^m}) \arrow[d,"\kappa_{X,q^m}"] \\
			\operatorname{Sec}_X(\mathbb F_{q^n}) \arrow[r,"\operatorname{res}_{m/n}"'] &
			\operatorname{Sec}_X(\mathbb F_{q^m}).
		\end{tikzcd}
	\end{equation*}
	The upper arrow is the inclusion of rational points, and the commutativity follows from base change of the sections induced by points.
\end{remark}

The following criterion uses the argument of Tamagawa in \cite[Proposition~(2.8)(iv)]{MR1478817}, which detects sections induced by points from the existence of rational points on finite covers.

\begin{lemma}\label{lem:point-section-criterion}
	Let $X$ be a smooth curve over $\mathbb F_q$ and let $s:G_{\mathbb F_q}\to\Pi_X^{(\ab)}$ be a section.
	Then the following conditions are equivalent.
	\begin{enumerate}[(a)]
		\item The section $s$ is point-theoretic.
		\item For every open subgroup $H\subseteq\Pi_X^{(\ab)}$ containing $s(G_{\mathbb F_q})$, the finite tame cover $V_H\to X$ corresponding to the inverse image of $H$ in $\Pi_X$ satisfies $V_H(\mathbb F_q)\ne\varnothing$.
	\end{enumerate}
\end{lemma}
\begin{proof}
	The sets $V_H(\mathbb F_q)$ are finite.
	Thus the proof of \cite[Proposition~(2.8)(iv)]{MR1478817} applies to $\Pi_X^{(\ab)}$ with the covers $V_H$ in place of their compactifications and proves the equivalence.
\end{proof}

\begin{proposition}\label{prop:point-sections}
	Let $X_1,X_2$ be hyperbolic curves over $\mathbb F_q$, let $\Sigma$ be a set of primes containing a prime different from $p$, and let
	\begin{equation*}
		\Phi:\Pi_{X_1}^{(\AbAb{\Sigma})}
		\xrightarrow{\sim}\Pi_{X_2}^{(\AbAb{\Sigma})}
	\end{equation*}
	be a $G_{\mathbb F_q}$-isomorphism.
	Then the following hold.
	\begin{enumerate}[(1)]
		\item For $n\ge1$, let $\Phi_{\mathbb F_{q^n}}^{(\ab)}$ be the induced isomorphism on the geometrically abelian quotients over $\mathbb F_{q^n}$, and write
		\begin{equation*}
			\Phi_{q^n}^{\mathrm{Sec}}:
			\operatorname{Sec}_{X_1}(\mathbb F_{q^n})
			\xrightarrow{\sim}\operatorname{Sec}_{X_2}(\mathbb F_{q^n}),
			\qquad[s]\longmapsto[\Phi_{\mathbb F_{q^n}}^{(\ab)}\circ s].
		\end{equation*}
		These bijections preserve point-theoretic section classes, are $G_{\mathbb F_q}$-equivariant, and commute with restriction to $G_{\mathbb F_{q^m}}$ for $n\mid m$.
		\item There is a unique $G_{\mathbb F_q}$-equivariant bijection $u:X_1(\overline{\mathbb F}_p)\xrightarrow{\sim}X_2(\overline{\mathbb F}_p)$ whose restriction $u_{q^n}$ to $X_1(\mathbb F_{q^n})$ makes the following diagram commute for every $n\ge1$.
		\begin{equation}\label{eq:section-points}
			\begin{tikzcd}[column sep=large]
				X_1(\mathbb F_{q^n}) \arrow[r,"\kappa_{X_1,q^n}"] \arrow[d,"u_{q^n}"'] &
				\operatorname{Sec}^{\mathrm{pt}}_{X_1}(\mathbb F_{q^n}) \arrow[d,"\Phi_{q^n}^{\mathrm{Sec}}"] \\
				X_2(\mathbb F_{q^n}) \arrow[r,"\kappa_{X_2,q^n}"'] &
				\operatorname{Sec}^{\mathrm{pt}}_{X_2}(\mathbb F_{q^n}).
			\end{tikzcd}
		\end{equation}
	\end{enumerate}
\end{proposition}
\begin{proof}
	\noindent(1) The covers in Lemma~\ref{lem:point-section-criterion}(b) are geometrically connected, since their defining subgroups contain a section image, and geometrically abelian by construction.
	Over every $\mathbb F_{q^n}$, Proposition~\ref{prop:type-abelian} identifies the types and geometric pro-$\ell$ abelianizations of corresponding covers under $\Phi$, together with their $G_{\mathbb F_{q^n}}$-actions, for $\ell\in\Sigma\setminus\{p\}$.
	Thus the argument in the proof of \cite[Lemma~2.8]{MR4745885} applies with compactly supported cohomology on the covers themselves in place of the cohomology of their compactifications, and Lemma~\ref{lem:point-section-criterion} gives preservation of point-theoretic sections.
	Compatibility with restriction and the Galois action follows from the definition of $\Phi_{q^n}^{\mathrm{Sec}}$.

	\noindent(2) The bijections $\kappa_{X_i,q^n}$ therefore determine a unique bijection $u_{q^n}$ making~\eqref{eq:section-points} commute.
	By Remark~\ref{rem:section-functoriality}, these bijections are $G_{\mathbb F_q}$-equivariant and compatible with finite extensions, so their union gives $u$.
\end{proof}

We now use class field theory to identify the differences of sections with divisor classes.
Using the point-theoretic sections recovered above, we apply to generalized Jacobians the argument for proper curves proposed by Stix and described in \cite[Remark~3.4]{MR4167327}.
Let $X=X^{\cpt}\setminus D$ be a smooth curve over $\mathbb F_q$ with characteristic $p$, and write $J_D$ for the generalized Jacobian of $X^{\cpt}$ with modulus $D$.

The exact sequence $1\to\Delta_X\to\Pi_X\to G_{\mathbb F_q}\to1$ induces the exact sequence
\begin{equation}\label{eq:procyclic-ab}
	0\to\Delta_X^{\ab}/(\Fr_q-1)\Delta_X^{\ab}
	\longrightarrow\Pi_X^{\ab}\xrightarrow{\deg}G_{\mathbb F_q}\to0.
\end{equation}
Since $G_{\mathbb F_q}\cong\widehat{\mathbb Z}$, a section is uniquely determined by the image of $\Fr_q$, and every lift of $\Fr_q$ to $\Pi_X^{(\ab)}$ defines a section.
For any such lift $t$ and $a\in\Delta_X^{\ab}$, we have $ata^{-1}t^{-1}=(1-\Fr_q)a$ in $\Delta_X^{\ab}$, written additively.
Together with the exact sequence~\eqref{eq:procyclic-ab}, this gives a bijection
\begin{equation}\label{eq:sections-frobenius}
	\operatorname{Sec}_X(\mathbb F_q)
	\xrightarrow{\sim}\deg^{-1}(\Fr_q),
	\qquad [s]\longmapsto s(\Fr_q)^{\ab}.
\end{equation}
Here $\deg^{-1}(\Fr_q)$ is a subset of $\Pi_X^{\ab}$, and $s(\Fr_q)^{\ab}$ denotes the image under $\Pi_X^{(\ab)}\to\Pi_X^{\ab}$.
For $P\in X(\mathbb F_q)$, put $\Fr_{P,q}=s_P(\Fr_q)^{\ab}$.

\begin{lemma}\label{prop:reciprocity}
	Let $X=X^{\cpt}\setminus D$ be a smooth curve over $\mathbb F_q$ with generalized Jacobian $J_D$, and let $n\ge1$.
	Then the following hold.
	\begin{enumerate}[(1)]
		\item Under Artin reciprocity, transfer corresponds to pullback of divisor classes along $X_{\mathbb F_{q^n}}\to X$, and the following diagram is commutative with exact rows.
		\begin{equation}\label{eq:artin-transfer}
			\begin{tikzcd}[column sep=small]
				0 \arrow[r] &
				J_D(\mathbb F_q) \arrow[r] \arrow[d,hook] &
				\Pi_X^{\ab} \arrow[r,"\deg"] \arrow[d,"\operatorname{Ver}"] &
				G_{\mathbb F_q} \arrow[r] \arrow[d,"{g\mapsto g^n}"] &
				0 \\
				0 \arrow[r] &
				J_D(\mathbb F_{q^n}) \arrow[r] &
				\Pi_{X_{\mathbb F_{q^n}}}^{\ab} \arrow[r,"\deg"'] &
				G_{\mathbb F_{q^n}} \arrow[r] &
				0.
			\end{tikzcd}
		\end{equation}
		For $P,Q\in X(\mathbb F_q)$, the upper inclusion and transfer satisfy
		\begin{equation}\label{eq:artin-frobenius}
			[P-Q]\longmapsto\Fr_{P,q}-\Fr_{Q,q},
			\qquad\operatorname{Ver}(\Fr_{P,q})=\Fr_{P,q^n}.
		\end{equation}
		\item The bijections~\eqref{eq:sections-frobenius} make the following diagram commute.
		\begin{equation*}
			\begin{tikzcd}[column sep=large]
				\operatorname{Sec}_X(\mathbb F_q) \arrow[r,"\sim"] \arrow[d,"\operatorname{res}_{n/1}"'] &
				\deg^{-1}(\Fr_q) \arrow[d,"\operatorname{Ver}"] \\
				\operatorname{Sec}_X(\mathbb F_{q^n}) \arrow[r,"\sim"'] &
				\deg^{-1}(\Fr_{q^n}).
			\end{tikzcd}
		\end{equation*}
		Moreover, the map
		\begin{equation*}
			\operatorname{Ver}:\deg^{-1}(\Fr_q)\longrightarrow\deg^{-1}(\Fr_{q^n})
		\end{equation*}
		is injective.
	\end{enumerate}
\end{lemma}
\begin{proof}
	\noindent(1) The exact rows of~\eqref{eq:artin-transfer} and the Frobenius formula~\eqref{eq:artin-frobenius} follow from Artin reciprocity \cite[Chapter~VI, no.~25, p.~143; no.~28, Proposition~22; no.~29, Theorem~4]{MR918564}, and compatibility with pullback gives the commutativity of~\eqref{eq:artin-transfer} \cite[Chapter~VI, proof of Theorem~6, p.~158]{MR918564}.

	\noindent(2) For a section $s$, the transfer formula gives $\operatorname{Ver}(s(\Fr_q)^{\ab})=s(\Fr_q^n)^{\ab}=s(\Fr_{q^n})^{\ab}$, proving the commutativity in (2).
	Since $J_D(\mathbb F_q)\to J_D(\mathbb F_{q^n})$ is injective, the exact rows of~\eqref{eq:artin-transfer} give the injectivity of $\operatorname{Ver}$.
\end{proof}

For $b\in X(\overline{\mathbb F}_p)$, write
\begin{equation*}
	j_b:X_{\overline{\mathbb F}_p}(\overline{\mathbb F}_p)\longrightarrow J_D(\overline{\mathbb F}_p),
	\qquad P\longmapsto[P-b]
\end{equation*}
for the Abel--Jacobi map.

\begin{proposition}\label{prop:abel-jacobi-image}
	Let $X_1,X_2$ be hyperbolic curves over $\mathbb F_q$, let $\Sigma$ be a set of primes containing a prime different from $p$, and let $\Phi:\Pi_{X_1}^{(\AbAb{\Sigma})}\xrightarrow{\sim}\Pi_{X_2}^{(\AbAb{\Sigma})}$ be a $G_{\mathbb F_q}$-isomorphism.
	For $i=1,2$, write $D_i=X_i^{\cpt}\setminus X_i$.
	Let $u:X_1(\overline{\mathbb F}_p)\xrightarrow{\sim}X_2(\overline{\mathbb F}_p)$ be the bijection of Proposition~\ref{prop:point-sections}.
	Then $\Phi$ induces a group isomorphism $\psi:J_{D_1}(\overline{\mathbb F}_p)\xrightarrow{\sim}J_{D_2}(\overline{\mathbb F}_p)$ such that, for every $b_1\in X_1(\overline{\mathbb F}_p)$ and $b_2=u(b_1)$, the following diagram commutes.
	\begin{equation}\label{eq:reconstructed-abel-jacobi-image}
		\begin{tikzcd}[column sep=large]
			X_1(\overline{\mathbb F}_p) \arrow[r,"u"] \arrow[d,"j_{b_1}"'] &
			X_2(\overline{\mathbb F}_p) \arrow[d,"j_{b_2}"] \\
			J_{D_1}(\overline{\mathbb F}_p) \arrow[r,"\psi"'] &
			J_{D_2}(\overline{\mathbb F}_p).
		\end{tikzcd}
	\end{equation}
\end{proposition}
\begin{proof}
	The exact rows of~\eqref{eq:artin-transfer} identify the degree-zero subgroup of $\Pi_{X_{i,\mathbb F_{q^n}}}^{\ab}$ with $J_{D_i}(\mathbb F_{q^n})$.
	Restricting $\Phi_{\mathbb F_{q^n}}^{\ab}$ to these subgroups gives an isomorphism $\psi_{q^n}:J_{D_1}(\mathbb F_{q^n})\xrightarrow{\sim}J_{D_2}(\mathbb F_{q^n})$.
	By the section diagram~\eqref{eq:section-points} and the bijection~\eqref{eq:sections-frobenius}, the isomorphism $\Phi_{\mathbb F_{q^n}}^{\ab}$ sends $\Fr_{P,q^n}$ to $\Fr_{u_{q^n}(P),q^n}$.
	Since $[P-Q]$ corresponds to $\Fr_{P,q^n}-\Fr_{Q,q^n}$ by~\eqref{eq:artin-frobenius}, we obtain
	\begin{equation*}
		\psi_{q^n}([P-Q])=[u_{q^n}(P)-u_{q^n}(Q)]
		\qquad(P,Q\in X_1(\mathbb F_{q^n})).
	\end{equation*}
	Naturality of transfer and the transfer diagram~\eqref{eq:artin-transfer} show that the isomorphisms $\psi_{q^n}$ are compatible with finite extensions, so their union gives $\psi$.
	For $P,b_1\in X_1(\overline{\mathbb F}_p)$, choose a finite extension over which both are rational and apply this identity with $Q=b_1$.
	This gives $\psi\circ j_{b_1}=j_{b_2}\circ u$, as required.
\end{proof}

For $\sigma\in\Aut(\overline{\mathbb F}_p)$ and $P\in X(\overline{\mathbb F}_p)$, write $\sigma(P)$ for the corresponding point of $\sigma^*X$.
Zilber reconstructed a proper curve $X$ of genus $g\geq2$ up to an automorphism of $\overline{\mathbb F}_p$ from its Jacobian and its Abel--Jacobi image \cite[Theorem~1.3]{MR3178604}.
Booher and Voloch asked whether the generalized Jacobian and the Abel--Jacobi image determine a curve over a finite field up to a Frobenius twist \cite[Conjecture~2.6]{MR4329969}.
We apply the theorem of Castle--Dan-Cohen--Hasson to the Abel--Jacobi image recovered in Proposition~\ref{prop:abel-jacobi-image}.

\begin{theorem}\label{prop:finite-field}
	Let $X_1,X_2$ be smooth curves over a finite field $\mathbb F_q$ of characteristic $p$.
	Let $\Sigma$ be a set of primes containing a prime different from $p$.
	Assume that $X_1$ is hyperbolic and is not of type $(1,1)$.
	Then, for every $G_{\mathbb F_q}$-isomorphism
	\begin{equation*}
		\Phi:\Pi_{X_1}^{(\AbAb{\Sigma})}
		\xrightarrow{\sim} \Pi_{X_2}^{(\AbAb{\Sigma})},
	\end{equation*}
	there exist $\sigma\in\Aut(\overline{\mathbb F}_p)$ and an $\mathbb F_q$-isomorphism $\alpha:(\sigma|_{\mathbb F_q})^*X_1\xrightarrow{\sim}X_2$ such that the isomorphisms
	\begin{equation*}
		\Pi_{X_1}^{(\ab)}\xrightarrow{\sim}\Pi_{X_2}^{(\ab)}
	\end{equation*}
	induced by $\alpha\circ\sigma$ and $\Phi$ coincide up to conjugation by an element of $\Delta_{X_2}^{\ab}$.
\end{theorem}
\begin{proof}
	Proposition~\ref{prop:type-abelian} shows that $X_1$ and $X_2$ have the same type $(g,r)$.
	In particular, both curves are hyperbolic.
	Write $D_i=X_i^{\cpt}\setminus X_i$.
	Proposition~\ref{prop:point-sections} and Proposition~\ref{prop:abel-jacobi-image} give a $G_{\mathbb F_q}$-equivariant bijection $u:X_1(\overline{\mathbb F}_p)\xrightarrow{\sim}X_2(\overline{\mathbb F}_p)$ and a group isomorphism $\psi:J_{D_1}(\overline{\mathbb F}_p)\xrightarrow{\sim}J_{D_2}(\overline{\mathbb F}_p)$.
	Choose $b_1\in X_1(\overline{\mathbb F}_p)$ and put $b_2=u(b_1)$.
	The Abel--Jacobi diagram~\eqref{eq:reconstructed-abel-jacobi-image} gives $\psi\circ j_{b_1}=j_{b_2}\circ u$.

	The generalized Jacobians have dimension $g+\max\{r-1,0\}$ \cite[Chapter~V, genus formula on p.~77 and Theorem~1(c) on p.~88]{MR918564}.
	Hyperbolicity gives $r\geq3$ if $g=0$ and $r\geq1$ if $g=1$.
	Since $(g,r)\ne(1,1)$, both generalized Jacobians have dimension at least two.
	The identity $\psi\circ j_{b_1}=j_{b_2}\circ u$ and the bijectivity of $u$ show that $\psi$ carries $j_{b_1}(X_1(\overline{\mathbb F}_p))$ onto $j_{b_2}(X_2(\overline{\mathbb F}_p))$.
	Applying the theorem of Castle--Dan-Cohen--Hasson \cite[Proposition~3.22]{CastleDanCohenHasson2026} to the pointed compactifications $(X_{i,\overline{\mathbb F}_p}^{\cpt},b_i)$ with moduli $D_i$ and the group isomorphism $\psi$, we obtain $\sigma\in\Aut(\overline{\mathbb F}_p)$ and an isomorphism of pointed curves
	\begin{equation*}
		\alpha:(\sigma^*X_{1,\overline{\mathbb F}_p},\sigma(b_1))
		\xrightarrow{\sim}(X_{2,\overline{\mathbb F}_p},b_2)
	\end{equation*}
	such that $\alpha\circ\sigma$ induces $\psi$ on the groups of geometric points of the generalized Jacobians and the following diagram commutes.
	\begin{equation*}
		\begin{tikzcd}[column sep=large]
			X_1(\overline{\mathbb F}_p) \arrow[r,"{\alpha\circ\sigma}"] \arrow[d,"j_{b_1}"'] &
			X_2(\overline{\mathbb F}_p) \arrow[d,"j_{b_2}"] \\
			J_{D_1}(\overline{\mathbb F}_p) \arrow[r,"\psi"'] &
			J_{D_2}(\overline{\mathbb F}_p).
		\end{tikzcd}
	\end{equation*}
	Evaluating at $P$ gives
	\begin{equation*}
		j_{b_2}\bigl(\alpha(\sigma(P))\bigr)=j_{b_2}\bigl(u(P)\bigr)
		\qquad(P\in X_1(\overline{\mathbb F}_p)).
	\end{equation*}
	Over a finite extension $\mathbb F_{q^n}$ where $\alpha(\sigma(P)),u(P),b_2$ are rational, the Frobenius formula~\eqref{eq:artin-frobenius} and the bijection~\eqref{eq:sections-frobenius} give $[s_{\alpha(\sigma(P))}]=[s_{u(P)}]$.
	The injectivity of $\kappa_{X_2,q^n}$ in \cite[Lemma~2.4, (a)$\Leftrightarrow$(b)]{MR4745885} therefore gives $\alpha\circ\sigma=u$ on geometric points.
	Since $u$ is $G_{\mathbb F_q}$-equivariant and $\sigma$ commutes with $G_{\mathbb F_q}$, the isomorphism $\alpha$ descends over $\mathbb F_q$ to $(\sigma|_{\mathbb F_q})^*X_1\xrightarrow{\sim}X_2$.

	Put $h=\Phi^{(\ab)}\circ((\alpha\circ\sigma)_*^{(\ab)})^{-1}\in\Aut_{G_{\mathbb F_q}}(\Pi_{X_2}^{(\ab)})$.
	Since $\alpha\circ\sigma=u$, the section diagram~\eqref{eq:section-points} shows that $h$ fixes $[s_P]$ for every $n\ge1$ and $P\in X_2(\mathbb F_{q^n})$.
	Using the bijection~\eqref{eq:sections-frobenius}, the Chebotarev and inverse-limit arguments in \cite[proof of Theorem~2.16(iii), (iv), pp.~31--32]{MR4745885} give $h^{\ab}=\mathrm{id}$ and $h|_{\Delta_{X_2}^{\ab}}=\mathrm{id}$.
	For a lift $t\in\Pi_{X_2}^{(\ab)}$ of $\Fr_q$, the exact sequence~\eqref{eq:procyclic-ab} gives $h(t)t^{-1}\in(1-\Fr_q)\Delta_{X_2}^{\ab}$, hence $h(t)=ata^{-1}$ for some $a\in\Delta_{X_2}^{\ab}$.
	Since $t$ and $\Delta_{X_2}^{\ab}$ topologically generate $\Pi_{X_2}^{(\ab)}$, we obtain $h=\Int(a)$, as required.
\end{proof}

\begin{remark}\label{rem:tamagawa}
	In the notation of the proof of Theorem~\ref{prop:finite-field}, suppose that $r\ge3$ and that $\Phi^{(\ab)}$ identifies the decomposition groups at all closed points of the compactifications, including the cusps, compatibly with finite extensions of the constant field.
	Then the class-field-theoretic arguments in \cite[proofs of Lemmas~2.13 and~2.14]{MR4745885} recover the multiplicative groups of the function fields, their valuations at all closed points, and the principal unit groups at the cusps.
	Passing to the algebraic closure of the constant field, the valuations and the principal units at three distinct cusps determine addition by \cite[Lemma~(4.7)]{MR1478817}.
\end{remark}

\section{Specialization}
\label{sec:specialization}

In this section we show that an isomorphism between the geometrically abelian-$\Sigma$-by-abelian fundamental groups of the generic fibers induces an isomorphism between the corresponding groups of the special fibers (Corollary~\ref{thm:specialization}).
Let $R$ be a henselian discrete valuation ring with fraction field $K$ and residue field $\kappa$.
Assume that $K$ has characteristic zero and that $\kappa$ is perfect.
Write $I_K=\ker(G_K\to G_\kappa)$ for the inertia group.
Let $\mathcal X$ be a smooth curve over $R$ with generic fiber $X_K$ and special fiber $X_\kappa$.
Here and below a smooth curve over $R$ is the complement of a finite \'etale divisor in a smooth proper curve over $R$ with geometrically connected fibers.
Choose compatible geometric points on the two fibers.
The specialization morphism of tame fundamental groups
\begin{equation*}
	\spmap:\Delta_{X_K}\twoheadrightarrow\Delta_{X_\kappa}
\end{equation*}
is surjective and is compatible with the outer Galois actions via $G_K\to G_\kappa$ \cite[Expos\'e~XIII, no.~2.10, pp.~390--391, and proof of Corollary~2.12, p.~394]{MR0354651}.
The action of $I_K$ on $\Delta_{X_K}^{\ab}$ determines the kernel of the induced specialization morphism
\[
	\spmap^{\ab}: \Delta_{X_K}^{\ab}\twoheadrightarrow\Delta_{X_\kappa}^{\ab}.
\]
For a prime $\lambda$ and a finitely generated $\mathbb Z_\lambda$-module $M$ with an action of $I_K$, write $M_{I_K}$ for its coinvariants and $M^{\mathrm{tf}}$ for its quotient by torsion.

\begin{lemma}\label{prop:abelspec}
	Let $\mathcal X$ be a smooth curve over a henselian discrete valuation ring $R$ with fraction field $K$ of characteristic zero and perfect residue field $\kappa$, and let $\lambda$ be a prime.
	Then specialization induces an isomorphism
	\begin{equation}\label{eq:abelspec}
		\left[\bigl((\Delta_{X_K}^\lambda)^{\ab}\bigr)_{I_K}\right]^{\mathrm{tf}}
		\xrightarrow{\sim}(\Delta_{X_\kappa}^\lambda)^{\ab}.
	\end{equation}
	Moreover, the kernel of $\spmap^{\ab}$ is trivial in residue characteristic zero and is pro-$p$ in residue characteristic $p>0$.
\end{lemma}
\begin{proof}
	For $\lambda\ne\operatorname{char}\kappa$, prime-to-characteristic specialization identifies the geometric pro-$\lambda$ abelianizations of the two fibers \cite[Expos\'e~XIII, Corollary~2.9 and no.~2.10, pp.~389--391]{MR0354651}.
	The group $(\Delta_{X_\kappa}^\lambda)^{\ab}$ is free over $\mathbb Z_\lambda$, and the inertia group $I_K$ acts trivially on it.
	This gives the specialization isomorphism~\eqref{eq:abelspec} in this case.

	Thus we may assume that $\lambda=p=\operatorname{char}\kappa>0$.
	Let $\mathcal J$ be the relative Jacobian of the smooth compactification of $\mathcal X$.
	Choose a section of the compactification over the strict henselization of $R$.
	The Abel--Jacobi morphisms on the two fibers give a commutative diagram
	\begin{equation}\label{eq:abel-jacobi-specialization}
		\begin{tikzcd}
			(\Delta_{X_K}^p)^{\ab} \arrow[r,two heads] \arrow[d,two heads,"\spmap^{\ab}"'] &
			T_p(\mathcal J_{\bar K}) \arrow[d,"\mathrm{red}"] \\
			(\Delta_{X_\kappa}^p)^{\ab} \arrow[r,"\sim"'] &
			T_p(\mathcal J_{\bar\kappa}).
		\end{tikzcd}
	\end{equation}
	Here $T_p$ denotes the projective limit of the groups of geometric $p^m$-torsion points.
	In characteristic $p$ every tame $p$-cover is unramified at the cusps and extends to the compactification.
	Abel--Jacobi identifies the abelianized fundamental group of $X^{\cpt}_{\bar\kappa}$ with the fundamental group of $\mathcal J_{\bar\kappa}$ \cite[Expos\'e~IX, Remark~5.8, p.~252]{MR0354651}.
	The pro-$p$ quotient of the latter is canonically $T_p(\mathcal J_{\bar\kappa})$ \cite[Expos\'e~XI, Theorem~2.1, p.~288]{MR0354651}.
	This gives the lower isomorphism in~\eqref{eq:abel-jacobi-specialization}.

	The target $(\Delta_{X_\kappa}^p)^{\ab}$ of the specialization morphism $\spmap^{\ab}$ is a free $\mathbb Z_p$-module.
	It therefore suffices to show that every $I_K$-invariant morphism $f:(\Delta_{X_K}^p)^{\ab}\to\mathbb Z_p$ factors through $\spmap^{\ab}$.
	Let $\mathcal G$ be a $p$-divisible group over the strict henselization of $R$.
	An $I_K$-invariant morphism $T_p(\mathcal G_{\bar K})\to\mathbb Z_p$ defines a morphism from the generic fiber of $\mathcal G$ to the constant group $\mathbb Q_p/\mathbb Z_p$.
	Tate's theorem extends this morphism of $p$-divisible groups over the strict henselization \cite[\S4.2, Theorem~4, p.~180]{MR231827}.
	Compatibility with reduction gives the factorization on Tate modules
	\begin{equation*}
		T_p(\mathcal G_{\bar K})
		\xrightarrow{\mathrm{red}} T_p(\mathcal G_{\bar\kappa})
		\longrightarrow \mathbb Z_p.
	\end{equation*}
	For $\mathcal G=\mu_{p^\infty}$, the special fiber has trivial Tate module.
	Thus $f$ vanishes on the inertia group $I_{s,(\Delta_{X_K}^p)^{\ab}}$ at each geometric cusp $s$.
	By the boundary exact sequence~\eqref{eq:boundary-tate}, their sum is $W_{-2}^{p}(X_K)$, so $f$ factors through the generic-fiber morphism $(\Delta_{X_K}^p)^{\ab}\to T_p(\mathcal J_{\bar K})$ in~\eqref{eq:abel-jacobi-specialization}.
	Taking $\mathcal G=\mathcal J[p^\infty]$ shows that the resulting morphism $T_p(\mathcal J_{\bar K})\to\mathbb Z_p$ factors through reduction to $T_p(\mathcal J_{\bar\kappa})$.
	The Abel--Jacobi diagram~\eqref{eq:abel-jacobi-specialization} now gives the desired factorization of $f$ through $\spmap^{\ab}$.
\end{proof}

\begin{proposition}\label{prop:kernel-formula}
	Let $\mathcal X$ be a smooth curve over a henselian discrete valuation ring $R$ with fraction field $K$ of characteristic zero and perfect residue field $\kappa$.
	Let $\Sigma$ be a nonempty set of primes with $\operatorname{char}\kappa\notin\Sigma$.
	Write
	\begin{equation*}
		\spmap^{\AbAb{\Sigma}}:
		\Delta_{X_K}^{\AbAb{\Sigma}}
		\twoheadrightarrow \Delta_{X_\kappa}^{\AbAb{\Sigma}}
	\end{equation*}
	for the specialization morphism.
	For a finite quotient $\pi:\Delta_{X_K}^{\AbAb{\Sigma}}\twoheadrightarrow G$, let $\pi^{\ab}:\Delta_{X_K}^{\ab}\to G^{\ab}$ be the induced morphism.
	Then $\pi$ factors through $\spmap^{\AbAb{\Sigma}}$ if and only if $\pi^{\ab}$ factors through $\spmap^{\ab}$.
	This criterion gives the following formula for the specialization kernel.
	\begin{equation*}
		\ker\spmap^{\AbAb{\Sigma}}
		=\bigcap_{\substack{
		    \pi:\Delta_{X_K}^{\AbAb{\Sigma}}\twoheadrightarrow G\\
		    G\text{ finite},\ \pi^{\ab}(\ker\spmap^{\ab})=1
		}}\ker \pi.
	\end{equation*}
\end{proposition}
\begin{proof}
	We also write $\pi$ for its composite with the projection $\Delta_{X_K}\to\Delta_{X_K}^{\AbAb{\Sigma}}$.
	If $\pi$ factors through specialization, the same holds for $\pi^{\ab}$.
	Conversely, assume that $\pi^{\ab}$ factors through $\spmap^{\ab}$ and let $Y_{\bar\kappa}\to X_{\bar\kappa}$ be the corresponding $G^{\ab}$-cover.
	Over the strict henselization of $R$, the inclusion of the special fiber induces an isomorphism on tame fundamental groups \cite[Expos\'e~XIII, no.~2.10, p.~391]{MR0354651}.
	Thus this cover lifts to a cover of $\mathcal X$ tamely ramified along its boundary.
	Write $Y_{\bar K}\to X_{\bar K}$ for its geometric generic fiber.
	At a point above a cusp the cover has the local form $t=u^e$ with $e$ invertible in $\kappa$.
	Hence its compactification is smooth and its boundary is finite \'etale \cite[Expos\'e~XIII, Propositions~5.4--5.5]{MR0354651}.

	It remains to specialize the $G'$-cover of $Y_{\bar K}$.
	Since $|G'|$ is invertible in $\kappa$, prime-to-characteristic specialization \cite[Expos\'e~XIII, Corollary~2.9 and no.~2.10, pp.~389--391]{MR0354651} gives a factorization
	\begin{equation*}
		\pi|_{\Delta_{Y_{\bar K}}}:\Delta_{Y_{\bar K}}
		\xrightarrow{\spmap} \Delta_{Y_{\bar\kappa}}
		\longrightarrow G'.
	\end{equation*}
	Let $x$ lie in the kernel of $\spmap:\Delta_{X_K}\to\Delta_{X_\kappa}$.
	The image of $x$ in $G^{\ab}$ is trivial by the assumption on $\pi^{\ab}$, so $x\in\Delta_{Y_{\bar K}}$.
	Its image in $\Delta_{Y_{\bar\kappa}}\subset\Delta_{X_\kappa}$ is $\spmap(x)=1$.
	The factorization of $\pi|_{\Delta_{Y_{\bar K}}}$ therefore gives $\pi(x)=1$.
	Thus $\pi$ factors through $\Delta_{X_\kappa}$, and hence through $\Delta_{X_\kappa}^{\AbAb{\Sigma}}$ since $G'$ is an abelian $\Sigma$-group.
	Intersecting the kernels of the finite quotients that factor through specialization gives the stated formula for the specialization kernel.
	The specialization isomorphism~\eqref{eq:abelspec} shows that the action of $I_K$ determines $\ker\spmap^{\ab}$ and hence this intersection.
\end{proof}

Let $R$ now be a regular local ring with fraction field $K$ of characteristic zero and perfect residue field $\kappa$.
To specialize to its closed point $s$, choose a chain of prime ideals
\begin{equation*}
	(0)=\mathfrak p_0\subsetneq\mathfrak p_1\subsetneq\cdots
	\subsetneq\mathfrak p_d=\mathfrak m_R,\qquad d=\dim R,
\end{equation*}
such that $R/\mathfrak p_j$ is regular and $\kappa(\mathfrak p_j)$ has characteristic zero for $j<d$.
To obtain the chain, take one regular parameter at a time.
In mixed characteristic $p$ and dimension at least two, choose the parameter outside the height-one primes containing $p$ by prime avoidance (also avoiding $\mathfrak m_R^2$).
The quotient by this parameter is regular with fraction field of characteristic zero.
Induction gives the chain.
For consecutive primes, the local ring $(R/\mathfrak p_{j-1})_{\mathfrak p_j/\mathfrak p_{j-1}}$ is a discrete valuation ring with fraction field $\kappa(\mathfrak p_{j-1})$ and residue field $\kappa(\mathfrak p_j)$.
Fix compatible geometric points along this chain.

\begin{corollary}\label{thm:specialization}
	Let $R$ be a regular local ring with fraction field $K$ of characteristic zero and perfect residue field $\kappa$.
	Fix a chain of primes and compatible geometric points as above.
	For $i=1,2$, let $\mathcal X_i$ be a hyperbolic curve over $R$ with generic and special fibers $X_{i,K}$ and $X_{i,\kappa}$, respectively.
	Let $\Sigma$ be a nonempty set of primes with $\operatorname{char}\kappa\notin\Sigma$.
	Then the following hold.
	\begin{enumerate}[(1)]
		\item Every $G_K$-isomorphism
		\begin{equation*}
			\Phi:\Pi_{X_{1,K}}^{(\AbAb{\Sigma})}
			\xrightarrow{\sim} \Pi_{X_{2,K}}^{(\AbAb{\Sigma})}
		\end{equation*}
		induces along the chosen chain a $G_\kappa$-isomorphism
		\begin{equation*}
			\Phi_s:\Pi_{X_{1,\kappa}}^{(\AbAb{\Sigma})}
			\xrightarrow{\sim} \Pi_{X_{2,\kappa}}^{(\AbAb{\Sigma})}.
		\end{equation*}
		\item The assignment $\Phi\mapsto\Phi_s$ is functorial up to geometric conjugation, and the following diagram commutes.
		\begin{equation}\label{eq:specialization-square}
			\begin{tikzcd}
				\Delta_{X_{1,K}}^{\ab} \arrow[r,"\Phi_\Delta^{\ab}"] \arrow[d,two heads,"\spmap^{\ab}"'] &
				\Delta_{X_{2,K}}^{\ab} \arrow[d,two heads,"\spmap^{\ab}"] \\
				\Delta_{X_{1,\kappa}}^{\ab} \arrow[r,"(\Phi_s)_\Delta^{\ab}"'] &
				\Delta_{X_{2,\kappa}}^{\ab}.
			\end{tikzcd}
		\end{equation}
		Here the specialization morphisms $\spmap^{\ab}$ induce isomorphisms modulo every positive integer invertible in $R$.
	\end{enumerate}
\end{corollary}
\begin{proof}
	\noindent(1) By composing the specializations along the chosen chain, we may assume that $R$ is a discrete valuation ring.
	Passing to its henselization and restricting $\Phi$ to the inverse images of the decomposition group, we may assume that $R$ is henselian.
	By Lemma~\ref{prop:abelspec} and Proposition~\ref{prop:kernel-formula}, the restriction of $\Phi$ to the geometric groups identifies the two specialization kernels.
	It therefore induces an isomorphism
	\begin{equation*}
		\phi:\Delta_{X_{1,\kappa}}^{\AbAb{\Sigma}}
		\xrightarrow{\sim} \Delta_{X_{2,\kappa}}^{\AbAb{\Sigma}}.
	\end{equation*}
	The isomorphism $\phi$ respects the outer actions of the decomposition group.
	Both actions factor through its surjection onto $G_\kappa$, so $\phi$ also respects the outer $G_\kappa$-actions.
	The geometric kernels are topologically finitely generated and are center-free by Proposition~\ref{thm:centerfree}.
	Applying \cite[Lemma~1.6]{MR5118515} to the conjugation actions and the projections to $G_\kappa$ gives natural isomorphisms
	\begin{equation*}
		\Pi_{X_{i,\kappa}}^{(\AbAb{\Sigma})}
		\xrightarrow{\sim}
		\Aut\bigl(\Delta_{X_{i,\kappa}}^{\AbAb{\Sigma}}\bigr)
		\times_{\operatorname{Out}(\Delta_{X_{i,\kappa}}^{\AbAb{\Sigma}})}G_\kappa,
		\qquad i=1,2.
	\end{equation*}
	Conjugation by $\phi$ on the automorphism groups therefore induces a unique $G_\kappa$-isomorphism $\Phi_s$ extending $\phi$.

	\noindent(2) Uniqueness gives compatibility with composition and with geometric conjugation.
	Abelianizing the equality $\phi\circ\spmap=\spmap\circ\Phi_\Delta$ gives the specialization diagram~\eqref{eq:specialization-square}.
	By Lemma~\ref{prop:abelspec}, the specialization morphisms $\spmap^{\ab}$ are isomorphisms modulo each positive integer invertible in $R$.
\end{proof}

\section{Reconstruction in characteristic zero}
\label{sec:charzero}

We prove Theorem~\ref{thm:A} by specializing at a closed point with residue field $\mathbb F_p$.
The scheme of isomorphisms allows us to lift the resulting isomorphism of curves to the generic fiber.
We compare its action with that of the given $G_k$-isomorphism on a finite quotient of the geometric abelianization.

\begin{theorem}\label{thm:charzero}
	Let $X_1,X_2$ be hyperbolic curves over a field $k$ finitely generated over $\mathbb Q$, and let $\Sigma$ be a nonempty set of primes.
	Assume that $X_1$ is not of type $(1,1)$.
	Then for every $G_k$-isomorphism
	\begin{equation*}
		\Phi:\Pi_{X_1}^{(\AbAb{\Sigma})}
		\xrightarrow{\sim} \Pi_{X_2}^{(\AbAb{\Sigma})}
	\end{equation*}
	there exists a unique $k$-isomorphism $\alpha:X_1\xrightarrow{\sim}X_2$ such that the isomorphism $\alpha_*:\Delta_{X_1}^{\ab}\xrightarrow{\sim}\Delta_{X_2}^{\ab}$ induced by $\alpha$ coincides with the isomorphism induced by $\Phi$.
\end{theorem}
\begin{proof}
	By Proposition~\ref{prop:type-abelian}, the curves have the same type.
	Fix $\ell\in\Sigma$.
	The natural quotient $\Pi_{X_i}^{(\AbAb{\Sigma})}\twoheadrightarrow\Pi_{X_i}^{(\AbAb{\{\ell\}})}$ induces the identity on $\Delta_{X_i}^{\ab}$.
	Thus we may assume that $\Sigma=\{\ell\}$.

	We first choose an integer $N$ such that every isomorphism $a:X_{1,\bar k}\xrightarrow{\sim}X_{2,\bar k}$ satisfies
	\begin{equation}\label{eq:comparison-mod-N}
		a_*=\Phi_\Delta^{\ab}\pmod N
		\qquad \Longrightarrow
		\qquad a_*=\Phi_\Delta^{\ab}.
	\end{equation}
	For each geometric isomorphism $a$ with $a_*\ne\Phi_\Delta^{\ab}$, choose a finite quotient of $\Delta_{X_2}^{\ab}$ such that the composites of $a_*$ and $\Phi_\Delta^{\ab}$ with the quotient morphism are distinct.
	There are only finitely many such isomorphisms since $X_1$ is hyperbolic.
	Taking $N$ divisible by $3$ and by the exponents of these quotients gives the implication~\eqref{eq:comparison-mod-N}.
	Two geometric isomorphisms $a,b$ with $a_*=b_*\pmod 3$ coincide by \cite[Lemma~4.9]{MR4745885}, applied over a finite extension of $k$ where both are defined.
	Thus at most one geometric isomorphism induces $\Phi_\Delta^{\ab}$.
	Since $\Phi_\Delta^{\ab}$ is $G_k$-equivariant, every Galois conjugate of such an isomorphism induces the same morphism.
	Uniqueness then gives descent to $k$.
	It remains to construct a geometric isomorphism $a$ such that $a_*=\Phi_\Delta^{\ab}$ modulo $N$.

	Choose a finite extension $L/k$ over which all geometric isomorphisms between the curves and all their cusps are defined.
	Replacing $L$ by a finite extension, we may assume that $G_L$ acts trivially on $\Delta_{X_i}^{\ab}/N$ for $i=1,2$.
	Choose a smooth integral scheme $B$ of finite type over $\mathbb Z[1/(\ell N)]$ with function field $L$.
	After shrinking $B$, we may assume that the curves $X_{i,L}$ extend to hyperbolic curves $\mathcal X_i$ over $B$ and that their cusps extend to disjoint sections.
	For each bijection between the two sets of sections, the scheme of isomorphisms of the marked compactifications is a base change of the diagonal of the proper Deligne--Mumford stack of stable pointed curves \cite[Theorem~2.7]{MR0702953}.
	It is therefore finite and unramified over $B$.
	By the choice of $L$, the generic fiber of each isomorphism scheme is a disjoint union of $L$-points.
	There are only finitely many bijections between the sets of sections.
	After shrinking $B$ once more, we may assume that each isomorphism scheme is a disjoint union of copies of $B$.
	For every geometric point $\bar s\to B$, restriction to the generic fiber and to the fiber at $\bar s$ therefore gives the bijections
	\begin{equation}\label{eq:isom-restrictions}
		\operatorname{Isom}_L(X_{1,L},X_{2,L})
		\xleftarrow{\sim}\operatorname{Isom}_B(\mathcal X_1,\mathcal X_2)
		\xrightarrow{\sim}\operatorname{Isom}_{\bar s}(X_{1,\bar s},X_{2,\bar s}).
	\end{equation}
	The sheaves of geometric abelianizations modulo $N$ on $B$ are constant by the choice of $L$ and prime-to-characteristic specialization \cite[Expos\'e~XIII, Corollary~2.9]{MR0354651}.

	Choose a closed point $s\in B$ with residue field $\mathbb F_p$ \cite[Lemma~2.1]{MR1931963}, and let $\Phi_s$ be the specialization of $\Phi_L$ given by Corollary~\ref{thm:specialization}.
	Theorem~\ref{prop:finite-field} gives an element $\sigma\in G_{\mathbb F_p}$ and an $\mathbb F_p$-isomorphism $\alpha_s:X_{1,s}\xrightarrow{\sim}X_{2,s}$ such that $(\alpha_s\circ\sigma)_*=(\Phi_s)_\Delta^{\ab}$ on geometric abelianizations.
	Here the twist $(\sigma|_{\mathbb F_p})^*X_{1,s}$ equals $X_{1,s}$ since $\sigma$ fixes the prime field.

	By the restriction bijections~\eqref{eq:isom-restrictions}, the base change of $\alpha_s$ to $\bar s$ extends to a unique $B$-isomorphism.
	Let $\alpha:X_{1,L}\xrightarrow{\sim}X_{2,L}$ be its generic fiber.
	Since the sheaves of geometric abelianizations modulo $N$ are constant on $B$, the action of $\sigma$ modulo $N$ is trivial.
	Under the specialization isomorphisms, the diagram~\eqref{eq:specialization-square} therefore gives
	\begin{equation*}
		\alpha_*
		=(\alpha_s)_*
		=(\alpha_s\circ\sigma)_*
		=(\Phi_s)_\Delta^{\ab}
		=\Phi_\Delta^{\ab}\pmod N.
	\end{equation*}
	The implication~\eqref{eq:comparison-mod-N} now gives $\alpha_*=\Phi_\Delta^{\ab}$.
	The uniqueness argument above shows that $\alpha$ descends to $k$.
\end{proof}

Write $\Pi_X^{(3\text{-}\mathrm{solv})}=\Pi_X/[\Delta_X'',\Delta_X'']$ for the geometrically maximal three-step solvable quotient.

\begin{proposition}\label{prop:three-step-body}
	Let $X_1,X_2$ be hyperbolic curves over a field $k$ finitely generated over $\mathbb Q$.
	Then for every $G_k$-isomorphism
	\begin{equation*}
		\Phi:\Pi_{X_1}^{(3\text{-}\mathrm{solv})}
		\xrightarrow{\sim} \Pi_{X_2}^{(3\text{-}\mathrm{solv})}
	\end{equation*}
	there exists a unique $k$-isomorphism $\alpha:X_1\xrightarrow{\sim}X_2$ such that the isomorphisms $\Delta_{X_1}^{\ab}\to\Delta_{X_2}^{\ab}$ induced by $\alpha$ and by $\Phi$ coincide.
\end{proposition}
\begin{proof}
	The curves have the same type by Proposition~\ref{prop:type-abelian}.
	If their common type is different from $(1,1)$, Theorem~\ref{thm:charzero} applied to the geometrically metabelian quotient gives the assertion.
	Thus we may assume that the common type is $(1,1)$.
	Take the unique cusp of each $X_i$ as the origin of the elliptic curve $E_i=X_i^{\cpt}$ over $k$.
	Let $p_1:V_1=E_1\setminus E_1[2]\to X_1$ be multiplication by $2$ and let $p_2:V_2\to X_2$ be the cover corresponding under $\Phi$ to the image of $\Pi_{V_1}$.
	Since $r_i=1$, the geometric abelian cover defined by $\Delta_{X_i}^{\ab}/2$ extends to $E_{i,\bar k}$ by the exact sequence~\eqref{eq:boundary-tate}.
	On $E_{i,\bar k}$ this quotient gives multiplication by $2$.
	The kernels of reduction modulo $2$ correspond under $\Phi_\Delta^{\ab}$, so $p_2$ is also a multiplication-by-$2$ cover over $\bar k$.
	The inclusion $\Delta_{X_i}'\subseteq\Delta_{V_i}$ gives $[\Delta_{X_i}'',\Delta_{X_i}'']\subseteq\Delta_{V_i}''$.
	Since $\Phi$ maps the image of $\Pi_{V_1}$ onto the image of $\Pi_{V_2}$, its restriction induces a $G_k$-isomorphism
	\begin{equation*}
		\Pi_{V_1}^{(\mathrm{meta})}\xrightarrow{\sim}\Pi_{V_2}^{(\mathrm{meta})}.
	\end{equation*}

	Apply Proposition~\ref{prop:type-abelian} to the geometrically metabelian quotient of $\Phi$ and the corresponding covers $V_i$.
	Since $V_1$ has type $(1,4)$, so does $V_2$.
	Theorem~\ref{thm:charzero} now gives a $k$-isomorphism $v:V_1\xrightarrow{\sim}V_2$ inducing the prescribed isomorphism on geometric abelianizations.
	By choosing identifications of the geometric compactifications of the covers with $E_{i,\bar k}$, we may assume that $p_{i,\bar k}=[2]$ on $V_{i,\bar k}$.
	The extension of $v$ to the compactifications sends $E_1[2]$ onto $E_2[2]$.
	It therefore has the form $y\mapsto a(y)+T$ for an isomorphism of elliptic curves $a:E_{1,\bar k}\xrightarrow{\sim}E_{2,\bar k}$ and some $T\in E_2[2]$.
	Thus $p_2v=a p_1$ on $V_{1,\bar k}$.
	Since $p_1,p_2$ and $v$ are defined over $k$ and $p_1$ is surjective, this identity shows that every Galois conjugate of $a$ equals $a$.
	Its restriction descends to a $k$-isomorphism $\alpha:X_1\xrightarrow{\sim}X_2$.
	The induced morphisms $\alpha_*$ and $\Phi_\Delta^{\ab}$ coincide on $(p_1)_*(\Delta_{V_1}^{\ab})=2\Delta_{X_1}^{\ab}$.
	They coincide on all of $\Delta_{X_1}^{\ab}$ since $\Delta_{X_2}^{\ab}$ is torsion-free.
	Uniqueness follows from \cite[Lemma~4.9]{MR4745885}.
\end{proof}

\begin{remark}\label{thm:counterexample-body}
	We give a counterexample to Theorem~\ref{thm:charzero} in type $(1,1)$.
	Let $E_1,E_2$ be the elliptic curves over $\mathbb C$ with period lattices $\mathfrak a=(2,1+\sqrt{-5})$ and $\mathcal O=\mathbb Z[\sqrt{-5}]$, respectively.
	These lattices are not homothetic.
	Otherwise the ideal $\mathfrak a$ of norm $2$ would be principal, whereas $a^2+5b^2=2$ has no integral solution.
	Thus $E_1$ and $E_2$ are not isomorphic over $\mathbb C$.
	The maps $z\mapsto z$ and $z\mapsto(1+\sqrt{-5})z/2$ between the universal covers induce isogenies $E_1\to E_2$ of degrees $2$ and $3$, respectively.
	Both lattices are invertible ideals of the full ring of integers $\mathcal O$ of $\mathbb Q(\sqrt{-5})$, so both curves have complex multiplication by $\mathcal O$.
	Their $j$-invariants are algebraic, so they admit models over a number field \cite[Appendix~C, Corollary~11.1.1(b); Chapter~III, Proposition~1.4(b), (c)]{MR2514094}.
	The kernels of the two isogenies consist of torsion points.
	Taking the corresponding quotients and enlarging the field to identify them with $E_2$, we may assume that both isogenies are defined over the same number field $k$ \cite[Chapter~III, Proposition~4.12 and Remark~4.13.2]{MR2514094}.
	Put $X_i=E_i\setminus\{0\}$.
	On the $\lambda$-adic Tate modules, use the degree-$2$ isogeny for $\lambda\ne2$ and the degree-$3$ isogeny for $\lambda=2$.
	Their product gives a $G_k$-isomorphism
	\begin{equation*}
		\Delta_{X_1}^{\ab}=\prod_\lambda T_\lambda(E_1)
		\xrightarrow{\sim}\prod_\lambda T_\lambda(E_2)=\Delta_{X_2}^{\ab}.
	\end{equation*}
	Choose standard generators for the geometric metabelian fundamental group of each punctured torus.
	The outer Galois action preserves the conjugacy class of cusp inertia \cite[Theorem~3.4]{ChenDeligne2026}.
	Abelianization maps the stabilizer of this class isomorphically onto $\operatorname{GL}_2(\widehat{\mathbb Z})$ \cite[Theorem~2.29]{ChenDeligne2026}.
	Choose an isomorphism of the geometric metabelian groups whose outer class is the inertia-preserving lift of the preceding isomorphism on abelianizations.
	The isomorphism on abelianizations is $G_k$-equivariant.
	Injectivity of abelianization on the stabilizer then implies that the chosen outer isomorphism respects the outer $G_k$-actions on the geometric metabelian groups.
	The geometric metabelian groups have trivial center by Proposition~\ref{thm:centerfree}.
	Thus the fiber-product description in \cite[Lemma~1.6]{MR5118515} extends the geometric isomorphism to a $G_k$-isomorphism $\Pi_{X_1}^{(\mathrm{meta})}\xrightarrow{\sim}\Pi_{X_2}^{(\mathrm{meta})}$.
\end{remark}

\section{Inertia groups at the cusps}\label{sec:peripheral}

We characterize the inertia groups at the cusps by cyclotomic type and normal terminality (Proposition~\ref{pell:peripheral}) and recover the Galois action on the set of cusps (Corollary~\ref{cor:cusp-bijection}).

Let $X$ be a smooth curve over a field $k$ and let $\ell$ be a prime different from $\operatorname{char}(k)$.
Write $\Pi_X^{(\mathrm{meta},\ell)}$ for the quotient of $\Pi_X$ with geometric kernel $(\Delta_X^\ell)^{\mathrm{meta}}$.
For a lift $\tilde s$ of a geometric cusp to this metabelian cover, we omit the group from the subscript and write
\begin{equation*}
	D_{\tilde s}=\operatorname{Stab}_{\Pi_X^{(\mathrm{meta},\ell)}}(\tilde s),
	\qquad I_{\tilde s}=D_{\tilde s}\cap(\Delta_X^\ell)^{\mathrm{meta}}.
\end{equation*}

Nakamura characterizes the elements conjugate to elements of an inertia group in a pro-$\ell$ punctured hyperbolic surface group by their images in $H^{\ab}/\ell H^{\ab}$ as $H$ ranges over the open subgroups containing the given element \cite[Lemma~(2.1.4)]{MR1298541}.
In the metabelian quotient we use the integral abelianizations of the open subgroups containing the commutator subgroup (Lemma~\ref{lem:trueSigma}).
Write $\langle\!\langle S\rangle\!\rangle_G$ for the closed normal subgroup of $G$ generated by $S$.

\begin{lemma}\label{lem:abelian-covers-normal-closure}
	Let $\ell$ be a prime, let $G$ be a metabelian pro-$\ell$ group, and let $I_1,\ldots,I_r$ be closed subgroups.
	Suppose that $G\to G^{\ab}$ is injective on each $I_j$ and that their images intersect pairwise trivially.
	Let $1\ne z\in G$.
	Then the following conditions are equivalent.
	\begin{enumerate}[(i)]
		\item For every open subgroup $H$ containing $G'$ and $z$, the element $z$ satisfies
			\begin{equation*}
				z\in H'\,\langle\!\langle H\cap I_1,\ldots,H\cap I_r\rangle\!\rangle_G.
			\end{equation*}
		\item There exist $j$ and $x\in I_j$ such that $x^{\ab}=z^{\ab}$ and $z\in\langle\!\langle x\rangle\!\rangle_G$.
	\end{enumerate}
	Moreover, if these conditions hold, then $z^{\ab}\ne1$ and the pair $(j,x)$ is unique.
\end{lemma}
\begin{proof}
	Put $K=G'\overline{\langle z\rangle}$.
	The intersection of the open subgroups $H$ in (i) is $K$.
	In each finite quotient of $G$, the images of $H$ and of $H\cap I_j$ eventually coincide with the images of $K$ and of $K\cap I_j$, respectively, by compactness.
	Thus (i) is equivalent to
	\begin{equation*}
		z\in K'\,\langle\!\langle K\cap I_1,\ldots,K\cap I_r\rangle\!\rangle_G.
	\end{equation*}
	Assume (i).
	If $z^{\ab}=1$, then $K=G'$ is abelian and every $K\cap I_j$ is trivial.
	This containment would give $z=1$.
	Thus $\overline{\langle z^{\ab}\rangle}$ is nontrivial.
	Projection to $G^{\ab}$ shows that the images of $K\cap I_j$ generate $\overline{\langle z^{\ab}\rangle}$.
	The closed subgroups of this procyclic pro-$\ell$ group are linearly ordered, whereas the images of the $K\cap I_j$ intersect pairwise trivially.
	Hence exactly one $K\cap I_j$ maps onto $\overline{\langle z^{\ab}\rangle}$, and all the other intersections are trivial.

	Since $I_j\to G^{\ab}$ is injective, there is a unique $x\in I_j$ above $z^{\ab}$ and $K\cap I_j=\overline{\langle x\rangle}$.
	Now $K=G'\overline{\langle x\rangle}$, so $K/\langle\!\langle x\rangle\!\rangle_G$ is a quotient of the abelian group $G'$.
	Thus $K'\subseteq\langle\!\langle x\rangle\!\rangle_G$, and the displayed containment gives (ii).
	Conversely, in (ii) we have $x\in K\cap I_j\subseteq H\cap I_j$ for every $H$ in (i), which proves (i).
\end{proof}

\begin{lemma}\label{lem:fixed-point-coefficients}
	Let $\ell$ be a prime and let a pro-$\ell$ group $P$ act continuously on a tower of finite sets $S_n$ with surjective equivariant maps $\pi_{mn}:S_m\to S_n$ for $m\ge n$, and put $S=\varprojlim_n S_n$.
	Let $\varepsilon:\mathbb Z_\ell[S_n]\to\mathbb Z_\ell$ send each basis element $e_t$ to $1$, and let $(\pi_{mn})_*$ send $e_t$ to $e_{\pi_{mn}(t)}$.
	Then $P$ fixes a point of $S$ if and only if there exist $w_n\in\mathbb Z_\ell[S_n]$ such that
	\begin{enumerate}[(i)]
		\item $\varepsilon(w_n)=1$ for every $n$,
		\item $(\pi_{mn})_*w_m=w_n$ for $m\ge n$, and
		\item $g w_n=w_n$ for every $g\in P$ and every $n$.
	\end{enumerate}
	Moreover, if at most one point of $S$ has finite $P$-orbit, then every family satisfying \textup{(i)--(iii)} has the form $w_n=e_{t_n}$, where $(t_n)_n$ is the unique fixed point in $S$.
\end{lemma}
\begin{proof}
	A fixed point $(t_n)_n$ gives the family $(e_{t_n})_n$.
	Conversely, an invariant sum has constant coefficient on each $P$-orbit in $S_n$.
	Every orbit of size greater than one has size divisible by $\ell$.
	Thus the equality $\varepsilon(w_n)=1$ forces a fixed point at each level.
	Projecting a fixed point at level $n$ gives compatible fixed points at the first $n$ levels, so compactness gives a fixed point in $S$.

	The $P$-invariant families form the closed span of the sums over finite $P$-orbits in $S$ \cite[Proposition~2.2]{ArdakovCentre}.
	Under the additional hypothesis, the fixed point $(t_n)_n$ is the only point of $S$ with finite orbit.
	Every invariant family is therefore a multiple of $(e_{t_n})_n$, and the equality $\varepsilon(w_n)=1$ makes the multiple equal to $1$.
\end{proof}

\begin{definition}\label{def:cyclotomic-normalizer}
	Let $I$ be a closed subgroup of a profinite group $G$, and write $N_G(I)=\{g\in G\mid gIg^{-1}=I\}$ for its normalizer.
	We call $I$ \emph{normally terminal} in $G$ if $N_G(I)=I$ \cite[Definition~0.1(iii)]{MR2059759}.
	Let $X$ be a smooth geometrically connected curve over a field $k$, and let $\ell$ be a prime different from $\operatorname{char}(k)$.
	Let $p:\Pi_X^{(\mathrm{meta},\ell)}\twoheadrightarrow G_k$ be the projection and $\chi_\ell:G_k\to\mathbb Z_\ell^\times$ the cyclotomic character.
	Let $I\subset(\Delta_X^\ell)^{\mathrm{meta}}$ be a nontrivial closed procyclic subgroup and put $N=N_{\Pi_X^{(\mathrm{meta},\ell)}}(I)$.
	We call $I$ \emph{of cyclotomic type} if both of the following conditions hold.
	\begin{enumerate}[(i)]
		\item $p(N)$ is open in $G_k$.
		\item $hzh^{-1}=z^{\chi_\ell(p(h))}$ for every $h\in N$ and $z\in I$.
	\end{enumerate}
\end{definition}
Under conditions (i) and (ii), the full normalizer $N$ satisfies Nakamura's conditions for a cyclotomic normalizer of a generator of $I$ \cite[p.~94, definition preceding Theorem~(2.1.1)]{MR1298541}.

\begin{proposition}\label{pell:peripheral}
	Let $X$ be a smooth curve of type $(g,r)$ over a field $k$ finitely generated over $\mathbb Q$, with $r\ge3$.
	Let $\ell$ be a prime and let $I\subset(\Delta_X^\ell)^{\mathrm{meta}}$ be a nontrivial closed procyclic subgroup.
	Then $I$ is an inertia group at a cusp if and only if $I$ is of cyclotomic type and normally terminal in $(\Delta_X^\ell)^{\mathrm{meta}}$.
\end{proposition}
\begin{proof}
	Let $p:\Pi_X^{(\mathrm{meta},\ell)}\to G_k$ be the projection and put $N=N_{\Pi_X^{(\mathrm{meta},\ell)}}(I)$.
	If $I$ is open in $I_{\tilde s}$ for a lift $\tilde s$ of a cusp $s$, then $\tilde s$ is unique by \cite[Lemma~1.11(3)]{MR4745885}.
	Hence $N$ fixes $\tilde s$, and $D_{\tilde s}$ normalizes $I$ because $I$ is characteristic in $I_{\tilde s}$.
	Thus
	\begin{equation}\label{eq:cusp-normalizers}
		N=D_{\tilde s},
		\qquad N_{(\Delta_X^\ell)^{\mathrm{meta}}}(I)=I_{\tilde s}.
	\end{equation}
	The image $p(D_{\tilde s})=G_{k(s)}$ is open in $G_k$, and $D_{\tilde s}$ acts on $I_{\tilde s}$ by $\chi_\ell\circ p$ \cite[proof of Theorem~(2.1.1), pp.~94--95]{MR1298541}.
	Thus the subgroup $I$ is of cyclotomic type.
	The equality $N_{(\Delta_X^\ell)^{\mathrm{meta}}}(I)=I_{\tilde s}$ shows that $I$ is normally terminal exactly when $I=I_{\tilde s}$.

	It therefore suffices to show that every $I$ of cyclotomic type is open in the inertia group at a cusp.
	For a generator $z$ of $I$, we first determine the cusp $s$ from $z^{\ab}$.
	Lemma~\ref{lem:fixed-point-coefficients} will then determine the lift of $s$ on the abelian cover, and the Hochschild--Serre five-term exact sequence will give the required conjugacy.
	Choose one metabelian lift $\tilde s$ of each cusp.
	Since $r\ge3$, each $I_{\tilde s}$ maps isomorphically onto $I_{s,(\Delta_X^\ell)^{\ab}}$, and these lines intersect pairwise trivially by the description of cusp inertia in~\eqref{eq:boundary-tate}.

	Let $H$ be any open subgroup of $(\Delta_X^\ell)^{\mathrm{meta}}$ containing the geometric commutator subgroup and $z$.
	Replacing $k$ by a finite extension, we may assume that the geometric abelian cover corresponding to $H$ is defined over $k$.
	Write $V$ for this cover.
	Then $H^{\ab}\simeq(\Delta_V^\ell)^{\ab}$ by Lemma~\ref{lem:trueSigma}.
	On the open subgroup $p(N\cap\operatorname{im}(\Pi_V\to\Pi_X^{(\mathrm{meta},\ell)}))$ of $G_k$, the class of $z$ in $H^{\ab}$ transforms by $\chi_\ell$.
	By the cyclotomic criterion~\eqref{eq:cyclotomic-cusp-classes}, this class belongs to $W_{-2}^{\ell}(V)$, the span of the cusp inertia classes of $V$.

	The corresponding inertia groups in $H$ are the subgroups $g(H\cap I_{\tilde s})g^{-1}$ for $g\in(\Delta_X^\ell)^{\mathrm{meta}}$ and $\tilde s$ among the chosen lifts.
	This gives condition (i) of Lemma~\ref{lem:abelian-covers-normal-closure}.
	Hence there is a unique cusp $s$ and a unique $x\in I_{\tilde s}$ for the chosen lift such that
	\begin{equation*}
		0\ne z^{\ab}=x^{\ab}\in I_{s,(\Delta_X^\ell)^{\ab}},
		\qquad z\in\langle\!\langle x\rangle\!\rangle_{(\Delta_X^\ell)^{\mathrm{meta}}}.
	\end{equation*}

	By the fiber description~\eqref{eq:abelian-cusp-fiber}, we identify the fiber of the geometric abelian cover above $s$ with
	\begin{equation*}
		B=(\Delta_X^\ell)^{\ab}/I_{s,(\Delta_X^\ell)^{\ab}}.
	\end{equation*}
	The image of $\tilde s$ is the origin.
	Choose a finite extension $L/k$ splitting the cusps with $G_L\subset p(N)$, and choose $h\in N$ over an arithmetic Frobenius at a point of good reduction away from $\ell$ over $L$.
	The difference of two periodic lifts is fixed by a power of the linear action of $h$ on $B$.
	The weights in the exact sequence~\eqref{eq:boundary-tate} show that all eigenvalues of this action have absolute value greater than one.
	Thus at most one lift is periodic.
	Replacing $h$ by a positive power, we may assume that its affine action on $B/\ell B$ is trivial.
	The affine action of $h$ on $B$ now generates a closed pro-$\ell$ group $P$.
	We will apply Lemma~\ref{lem:fixed-point-coefficients} to the coefficients of $z$ at the cusps over $s$.

	Put $C=\overline{\langle z^{\ab}\rangle}$, and let $K_n$ be the inverse image of $C+\ell^n (\Delta_X^\ell)^{\ab}$ in $(\Delta_X^\ell)^{\mathrm{meta}}$.
	On the corresponding cover the cusps above $s$ form the set $S_n=B/\ell^n B$.
	For $t\in S_n$, let $x_{n,t}\in K_n^{\ab}$ be the class of a geometric conjugate of $x$ at a lift of $t$.
	Two such lifts differ by an element of $K_n$, so $x_{n,t}$ is well defined.
	Each $x_{n,t}$ maps to $z^{\ab}\ne0$ in $(\Delta_X^\ell)^{\ab}$.
	By Lemma~\ref{lem:trueSigma} and the exact sequence~\eqref{eq:boundary-tate}, the only relation among the cusp generators of the cover involves cusps outside $S_n$ as well.
	Therefore the map
	\begin{equation*}
		\mathbb Z_\ell[S_n]\longrightarrow K_n^{\ab},
		\qquad e_t\longmapsto x_{n,t}
	\end{equation*}
	is injective.
	Since $z$ lies in $\langle\!\langle x\rangle\!\rangle_{(\Delta_X^\ell)^{\mathrm{meta}}}$, its class $[z]_n\in K_n^{\ab}$ has a unique preimage $w_n$.
	We verify the three conditions of Lemma~\ref{lem:fixed-point-coefficients}.
	\begin{enumerate}[(i)]
		\item Projection to $(\Delta_X^\ell)^{\ab}$ gives $\varepsilon(w_n)z^{\ab}=z^{\ab}$, so $\varepsilon(w_n)=1$.
		\item For $m\ge n$ the map $K_m^{\ab}\to K_n^{\ab}$ sends $x_{m,t}$ to $x_{n,\pi_{mn}(t)}$ and $[z]_m$ to $[z]_n$.
			Hence $(\pi_{mn})_*w_m=w_n$.
		\item Conjugation by $h$ sends $[z]_n$ to $\chi_\ell(p(h))[z]_n$ and $x_{n,t}$ to $\chi_\ell(p(h))x_{n,ht}$.
			Cancelling the common cyclotomic factor gives $h w_n=w_n$, so $w_n$ is $P$-invariant.
	\end{enumerate}
	Lemma~\ref{lem:fixed-point-coefficients} therefore gives a unique $P$-fixed lift $(t_n)_n$ with
	\begin{equation*}
		w_n=e_{t_n},\qquad [z]_n=x_{n,t_n}\qquad(n\ge1).
	\end{equation*}
	Choose a metabelian lift $\tilde t$ of $(t_n)_n$ and let $y\in I_{\tilde t}$ map to $z^{\ab}$.
	Then $zy^{-1}\in K_n'$ for every $n$.
	Put $K=\bigcap_n K_n$.
	In every finite quotient of the geometric group the images of $K_n$ stabilize at the image of $K$, so $\bigcap_n K_n'=K'$.
	Thus $[z]=[y]$ in $K^{\ab}$.
	Put $M=\ker(K\to C)$, the abelian geometric commutator subgroup, and let $C$ act on $M$ by conjugation through lifts to $K$.
	Since $C=\overline{\langle z^{\ab}\rangle}\cong\mathbb Z_\ell$, we have $H^2(C,\mathbb Q/\mathbb Z)=0$ for the trivial action by \cite[Proposition~(1.7.7)(ii)]{MR2392026}.
	Pontryagin duality applied to the Hochschild--Serre five-term exact sequence \cite[Proposition~(1.6.7)]{MR2392026} therefore gives $\ker(M\to K^{\ab})=(z^{\ab}-1)M$.
	Thus $zy^{-1}=(1-z^{\ab})g=gyg^{-1}y^{-1}$ for some $g\in M$, where $M$ is written additively in the middle expression, and hence $z=gyg^{-1}$.
	Hence $I$ is open in $I_{g\tilde t}$.
\end{proof}

\begin{corollary}\label{cor:cusp-bijection}
	Let $k$ be a field finitely generated over $\mathbb Q$, let $\ell$ be a prime, and let $X_i=X_i^{\cpt}\setminus D_i$ be smooth curves over $k$ with $r_i=\#D_i(\bar k)\ge3$ for $i=1,2$.
	Then the following hold.
	\begin{enumerate}[(1)]
		\item The action on cusp inertia groups gives a natural map
		\begin{equation*}
			\operatorname{Isom}_{G_k}\bigl(
					\Pi_{X_1}^{(\mathrm{meta},\ell)},
					\Pi_{X_2}^{(\mathrm{meta},\ell)}
				\bigr)/\Inn\bigl((\Delta_{X_2}^\ell)^{\mathrm{meta}}\bigr)\rightarrow \operatorname{Bij}_{G_k}\bigl(D_1(\bar k),D_2(\bar k)\bigr),\qquad [\Phi]\longmapsto\tau_\Phi.
		\end{equation*}
		Here $\operatorname{Bij}_{G_k}$ denotes the set of $G_k$-equivariant bijections.
		\item Fix a representative $\Phi$ of $[\Phi]$.
		Let $p_1:V_1\to X_1$ be a geometrically connected finite cover defined by an open subgroup $H_1\subset\Pi_{X_1}^{(\mathrm{meta},\ell)}$, and let $p_2:V_2\to X_2$ be the cover defined by $H_2=\Phi(H_1)$.
		Write $D_{V_i}=V_i^{\cpt}\setminus V_i$ for the reduced boundary of $V_i$.
		Then $\Phi$ induces a $G_k$-equivariant bijection $\tau_V$ making the following diagram commute.
		\begin{equation}\label{eq:cusp-cover-square}
			\begin{tikzcd}[column sep=large,row sep=2em]
				D_{V_1}(\bar k) \arrow[r,"\tau_V","\sim"'] \arrow[d,"p_1^{\cpt}"'] &
				D_{V_2}(\bar k) \arrow[d,"p_2^{\cpt}"] \\
				D_1(\bar k) \arrow[r,"\tau_\Phi","\sim"'] &
				D_2(\bar k).
			\end{tikzcd}
		\end{equation}
		\item In the setting of (2), if both covers are Galois over $\bar k$, let $\gamma_i\in\operatorname{Gal}(V_{i,\bar k}/X_{i,\bar k})$ correspond under the isomorphism induced by $\Phi_\Delta$.
		Then for every $t\in D_{V_1}(\bar k)$ we have
		\begin{equation}\label{eq:cusp-cover-action}
			\tau_V(\gamma_1 t)=\gamma_2\,\tau_V(t).
		\end{equation}
	\end{enumerate}
\end{corollary}
\begin{proof}
	\noindent(1) By Proposition~\ref{pell:peripheral} and the uniqueness of the lift with a given inertia group, each cusp lift $\tilde s$ corresponds to a unique lift $\tilde t$ with $\Phi_\Delta(I_{\tilde s})=I_{\tilde t}$.
	The normalizer identity~\eqref{eq:cusp-normalizers} gives $\Phi(D_{\tilde s})=D_{\tilde t}$.
	Applying the same construction to $\Phi^{-1}$ gives the inverse correspondence.
	The resulting bijection of lifts is $\Phi$-equivariant because the fundamental groups act on inertia groups by conjugation.
	Taking orbits under the full geometric groups gives the $G_k$-equivariant bijection $\tau_\Phi$ on the base cusps.
	Geometric conjugation fixes each orbit, so $\tau_\Phi$ depends only on $[\Phi]$.

	\noindent(2) The points of $D_{V_i}(\bar k)$ are the orbits of the lifts under the image of $\Delta_{V_i}$.
	Taking these orbits gives $\tau_V$.
	Passing to orbits under the full geometric groups gives the vertical maps $p_i^{\cpt}$ on cusps, so the cusp diagram~\eqref{eq:cusp-cover-square} commutes.
	The actions of $H_i$ on $D_{V_i}(\bar k)$ factor through $G_k$, so $\tau_V$ is $G_k$-equivariant.
	Intersecting the decomposition groups at corresponding lifts with $H_1$ and $H_2$ gives the corresponding decomposition groups for the covers.

	\noindent(3) If the covers are Galois over $\bar k$, the geometric groups act on these cusps through $\operatorname{Gal}(V_{i,\bar k}/X_{i,\bar k})$.
	The equivariance on lifts then gives the identity~\eqref{eq:cusp-cover-action}.
\end{proof}

\section{Isomorphisms of curves of genus zero}\label{pell:section}

In genus zero we show that $\Phi_\Delta^{\ab}$ determines $\Phi\in\Aut_{G_k}(\Pi_X^{(\mathrm{meta},\ell)})$ up to geometric conjugation.
We then prove Theorem~\ref{thm:B} by sending three corresponding cusps to $0,1,\infty$ and determining the remaining cusps on a cyclic cover.

For a closed subgroup $I$ of a profinite group $G$, write $[I]$ for its conjugacy class and $\operatorname{Out}(G,I)$ for the stabilizer of $[I]$ in $\operatorname{Out}(G)$.

\begin{lemma}\label{pell:conjugacy}
	Let $\ell$ be a prime and let $F$ be a free pro-$\ell$ group of finite rank $d\ge2$.
	Let $x_1$ be a member of a free basis of $F$ and put $I=\overline{\langle x_1\rangle}\subset F^{\mathrm{meta}}$.
	Let $[\varphi]\in\operatorname{Out}(F^{\mathrm{meta}},I)$ satisfy $\varphi^{\ab}=q\,\mathrm{id}$ on $F^{\ab}$ for some $q\in\mathbb Z_\ell^\times$ of infinite order.
	Then the map
	\begin{equation*}
		\bigl\{[\psi]\in\operatorname{Out}(F^{\mathrm{meta}},I)\mid
		[\psi][\varphi]=[\varphi][\psi]\bigr\}
		\longrightarrow\Aut(F^{\ab}),
		\qquad [\psi]\longmapsto\psi^{\ab}
	\end{equation*}
	is injective.
\end{lemma}
\begin{proof}
	Let $[\psi]\in\operatorname{Out}(F^{\mathrm{meta}},I)$ commute with $[\varphi]$, and suppose that $\psi^{\ab}=\mathrm{id}$.
	By choosing representatives of $[\varphi]$ and $[\psi]$, we may assume that $\varphi(I)=\psi(I)=I$.
	Extend $x_1$ to a free basis $x_1,\ldots,x_d$ of $F$.
	Write $\gamma_n$ for the $n$th closed lower central subgroup of $F^{\mathrm{meta}}$.
	Let $M$ be the discrete free metabelian group on $x_1,\ldots,x_d$, and let $\gamma_n M$ denote its $n$th lower central subgroup.
	Chen gives an integral basis of $\gamma_n M/\gamma_{n+1}M$ for $n\ge2$ \cite[(2.3) and Theorem~2]{MR42414}.
	The pro-$\ell$ completion of $M/\gamma_n M$ is $F^{\mathrm{meta}}/\gamma_n$, and pro-$\ell$ completion is exact on finitely generated nilpotent groups \cite[Lemma~2.8 and Theorem~3.2]{MR4800944}.
	Applying this to the kernel of $M/\gamma_{n+1}M\to M/\gamma_n M$ gives a $\mathbb Z_\ell$-basis of $\gamma_n/\gamma_{n+1}$ from Chen's basis.
	In degree two the basis consists of $[x_i,x_j]$ for $i<j$.

	Whenever $\psi$ is the identity modulo $\gamma_n$ $(n\ge2)$, the difference $\psi(g)g^{-1}$ is central modulo $\gamma_{n+1}$ and gives a homomorphism
	\begin{equation*}
		D_n(\psi):F^{\ab}\longrightarrow\gamma_n/\gamma_{n+1},
		\qquad g^{\ab}\longmapsto\psi(g)g^{-1}\bmod\gamma_{n+1}.
	\end{equation*}
	The automorphism $\varphi$ acts on $F^{\ab}$ by multiplication by $q$.
	The quotient $\gamma_n/\gamma_{n+1}$ is generated by $n$-fold commutators whose classes are multilinear in their entries from $F^{\ab}$, so the induced action on this quotient is multiplication by $q^n$.
	Conjugating the homomorphism $D_n(\psi)$ therefore gives
	\begin{equation*}
		D_n(\varphi\psi\varphi^{-1})(v)=q^n D_n(\psi)(q^{-1}v)=q^{n-1}D_n(\psi)(v)
		\qquad(v\in F^{\ab}).
	\end{equation*}

	An element normalizing $I$ centralizes $x_1$, since conjugation acts trivially on $F^{\ab}$.
	Thus $N_{F^{\mathrm{meta}}}(I)=C_{F^{\mathrm{meta}}}(x_1)=I$ by \cite[Theorem~1.5]{yamaguchi2026centerfreenessfinitestepsolvablegroups}.
	Hence any other lift of $[\psi]$ preserving $I$ is $\Int(x_1^a)\psi$ for some $a\in\mathbb Z_\ell$.
	Replacing $\psi$ by $\Int(x_1^a)\psi$ adds $a[x_1,x_2]$ to $D_2(\psi)(x_2^{\ab})$.
	Thus exactly one lift has coefficient zero at $[x_1,x_2]$.
	Conjugation by $\varphi$ multiplies that coefficient by $q$ and preserves $[\psi]$, so this lift commutes with $\varphi$.

	For the lift $\psi$ commuting with $\varphi$, the displayed conjugation formula gives $(q^{n-1}-1)D_n(\psi)=0$ whenever $\psi=\mathrm{id}\bmod\gamma_n$.
	The group $\gamma_n/\gamma_{n+1}$ is torsion-free and $q^{n-1}\ne1$ for $n\ge2$.
	Hence $D_n(\psi)=0$, which gives $\psi=\mathrm{id}\bmod\gamma_{n+1}$.
	Starting at $n=2$ gives $\psi=\mathrm{id}$ since $\bigcap_n\gamma_n=1$ for a pro-$\ell$ group.
\end{proof}

Automorphisms of a hyperbolic curve over a field finitely generated over $\mathbb Q$ act faithfully on its geometric pro-$\ell$ abelianization \cite[Lemma~4.9]{MR4745885}.
We now consider automorphisms over $G_k$ of the geometrically pro-$\ell$ metabelian fundamental group.

\begin{proposition}\label{pell:abelian-faithfulness}
	Let $X$ be a hyperbolic curve of genus zero over a field $k$ finitely generated over $\mathbb Q$, and let $\ell$ be a prime.
	Then the map
	\begin{equation*}
		\Aut_{G_k}\bigl(\Pi_X^{(\mathrm{meta},\ell)}\bigr)
		\big/\Inn\bigl((\Delta_X^\ell)^{\mathrm{meta}}\bigr)
		\longrightarrow
		\Aut_{G_k}\bigl((\Delta_X^\ell)^{\ab}\bigr),
		\qquad [\Phi]\longmapsto\Phi_\Delta^{\ab}
	\end{equation*}
	is injective.
\end{proposition}
\begin{proof}
	Let $\Phi\in\Aut_{G_k}(\Pi_X^{(\mathrm{meta},\ell)})$ satisfy $\Phi_\Delta^{\ab}=\mathrm{id}$.
	By the exact sequence~\eqref{eq:boundary-tate}, distinct cusps $s$ have distinct images $I_{s,(\Delta_X^\ell)^{\ab}}$.
	Corollary~\ref{cor:cusp-bijection} therefore shows that the restriction $\Phi_\Delta$ fixes the conjugacy class $[I_{\tilde s}]$ for every lift $\tilde s$ of a cusp.
	Fix one such lift.
	A generator of $I_{\tilde s}$ lifts to a member of a free basis of $\Delta_X^\ell$.

	Let $L/k$ be a finite extension splitting the cusps.
	Since $L$ contains only finitely many roots of unity, there is a $\sigma\in G_L$ for which $\chi_\ell(\sigma)$ has infinite order.
	In genus zero the exact sequence~\eqref{eq:boundary-tate} gives $W_{-2}^{\ell}(X)=(\Delta_X^\ell)^{\ab}$, so the action of $\sigma$ on $(\Delta_X^\ell)^{\ab}$ is multiplication by $\chi_\ell(\sigma)$.
	Since $\Phi$ lies over $G_k$, the outer class $[\Phi_\Delta]$ commutes with the image of $\sigma$ in $\operatorname{Out}((\Delta_X^\ell)^{\mathrm{meta}})$.
	Lemma~\ref{pell:conjugacy} applied to $[I_{\tilde s}]$ gives $[\Phi_\Delta]=1$.

	Choose $a\in(\Delta_X^\ell)^{\mathrm{meta}}$ with $\Phi_\Delta=\Int(a)$.
	The geometric kernel is center-free by Proposition~\ref{thm:centerfree}.
	Since $\Phi$ and $\Int(a)$ induce the same automorphisms on this kernel and on $G_k$, the fiber-product description in \cite[Lemma~1.6]{MR5118515} gives $\Phi=\Int(a)$ on $\Pi_X^{(\mathrm{meta},\ell)}$.
\end{proof}

Let $k$ be a field finitely generated over $\mathbb Q$ and let $\ell$ be a prime.
Write $\kappa_k:k^\times\to H^1(G_k,\mathbb Z_\ell(1))$ for the Kummer homomorphism.
If $\kappa_k(a)=0$, then $a$ has an $\ell^n$th root in $k$ for every $n\ge1$.
Adjoining the $\ell^n$th roots of the elements of $\langle a\rangle$ thus gives $k(\mu_{\ell^n})$, so \cite[Proposition~2.1.4]{MR4578639} applied to $\langle a\rangle$ and $\{1\}$ gives $a^N=1$ for some $N$ prime to $\ell$.
Conversely, raising to the $\ell$th power is an automorphism of a finite cyclic group of order prime to $\ell$.
Thus $\ker\kappa_k$ consists exactly of the roots of unity of order prime to $\ell$.

\begin{theorem}\label{pell:main}
	Let $X_1,X_2$ be hyperbolic curves of genus zero over a field $k$ finitely generated over $\mathbb Q$, and let $\ell$ be a prime.
	Then the natural map
	\begin{equation*}
		\operatorname{Isom}_k(X_1,X_2)
		\longrightarrow
		\operatorname{Isom}_{G_k}\bigl(
		    \Pi_{X_1}^{(\mathrm{meta},\ell)},
		    \Pi_{X_2}^{(\mathrm{meta},\ell)}
		\bigr)
		\big/\Inn\bigl((\Delta_{X_2}^\ell)^{\mathrm{meta}}\bigr)
	\end{equation*}
	is bijective.
\end{theorem}

\begin{proof}
	To prove surjectivity, take a class
	\begin{equation*}
		[\Phi]\in\operatorname{Isom}_{G_k}\bigl(
		    \Pi_{X_1}^{(\mathrm{meta},\ell)},
		    \Pi_{X_2}^{(\mathrm{meta},\ell)}
		\bigr)
		\big/\Inn\bigl((\Delta_{X_2}^\ell)^{\mathrm{meta}}\bigr).
	\end{equation*}
	Write $D_i=X_i^{\cpt}\setminus X_i$.
	Corollary~\ref{cor:cusp-bijection}(1) gives a $G_k$-equivariant bijection $\tau:D_1(\bar k)\xrightarrow{\sim}D_2(\bar k)$ induced by $[\Phi]$.
	Let $L/k$ be a finite Galois extension splitting the cusps.
	By choosing coordinates on the two compactifications over $L$, we may assume that $0,1,\infty$ are cusps of both curves and that $\tau$ fixes them.
	Let $\pi:\mathbb P^1_L\to\mathbb P^1_L$ be given by $z\mapsto z^{\ell^2}$, and put $V_i=\pi^{-1}(X_{i,L})$.
	Replacing $L$ by a larger finite Galois extension of $k$, we may assume that $D_{V_i}(L)=D_{V_i}(\bar k)$ for $i=1,2$.

	By Corollary~\ref{cor:cusp-bijection}, the isomorphism $\Phi_\Delta^{\ab}$ sends the inertia line at $a$ to the line at $\tau(a)$.
	The only relation among the cusp classes in the exact sequence~\eqref{eq:boundary-tate} is $\sum_a e_a=0$.
	Hence $\Phi_\Delta^{\ab}(e_a\otimes v)=e_{\tau(a)}\otimes uv$ for $v\in\mathbb Z_\ell(1)$ and a single $u\in\mathbb Z_\ell^\times$.
	The character of each cover is the projection to $\mu_{\ell^2}$ on inertia at $0$, its inverse at $\infty$, and trivial on the other cusp inertia groups.
	Thus the geometric characters correspond under $\zeta\mapsto\zeta^u$.
	The characters are also trivial on corresponding decomposition groups above $1$ since the fiber is split.
	These groups surject onto $G_L$, so $\Phi_L$ identifies the arithmetic covering subgroups.

	Proposition~\ref{prop:type-abelian} gives the induced $G_L$-isomorphism on the geometrically pro-$\ell$ abelian fundamental groups of the covers.
	The lifted bijection $\tau_\pi:D_{V_1}(L)\xrightarrow{\sim}D_{V_2}(L)$ of Corollary~\ref{cor:cusp-bijection} fixes the unique points above $0$ and $\infty$.
	By composing the isomorphism on fundamental groups and the bijection $\tau_\pi$ with the maps induced by $z\mapsto\tau_\pi(1)^{-1}z$ on $V_2$, we may assume that $\tau_\pi(1)=1$.
	The equivariance~\eqref{eq:cusp-cover-action} gives $\tau_\pi(\zeta z)=\zeta^u\tau_\pi(z)$ for $\zeta\in\mu_{\ell^2}$.
	Filling in all cusps except $1,\infty$ and using the coordinate $1-z$ now gives a $G_L$-automorphism of $\Pi_{\mathbb G_m}^{(\ell,\ab)}$.
	It acts by $u$ on $\mathbb Z_\ell(1)$ since $\pi$ is unramified at $1$, and preserves the conjugacy class of the section at the torus identity since $\tau_\pi(0)=0$.
	Comparing the point sections at $\zeta^{-1}z$ and $\tau_\pi(\zeta^{-1}z)$ in this coordinate \cite[Lemma~2.3]{yamaguchi2024refinedversiongeometricallymstep} gives
	\begin{equation}\label{eq:normalized-cusp-kummer}
		\kappa_L\bigl(1-\tau_\pi(z)/\zeta^u\bigr)=u\,\kappa_L(1-z/\zeta)
		\qquad(\zeta\in\mu_{\ell^2})
	\end{equation}
	for each $z\in D_{V_1}(L)\setminus\{\zeta,\infty\}$.

	Since $\tau_\pi(1)=1$, the equivariance~\eqref{eq:cusp-cover-action} gives $\tau_\pi(z)=z^u$ for $z\in\mu_{\ell^2}$.
	Thus $\tau_\pi$ permutes the roots in $\mu_{\ell^2}\setminus\{1\}$.
	Evaluating the factorization
	\begin{equation*}
		1+T+\cdots+T^{\ell^2-1}
		=\prod_{z\in\mu_{\ell^2}\setminus\{1\}}(T-z)
	\end{equation*}
	at $T=1$ gives $\prod_{z\in\mu_{\ell^2}\setminus\{1\}}(1-z)=\ell^2$.
	Taking $\zeta=1$ in the Kummer identity~\eqref{eq:normalized-cusp-kummer} and summing over these roots, we obtain
	\begin{equation*}
		\kappa_L(\ell^2)
		=\sum_{z\in\mu_{\ell^2}\setminus\{1\}}\kappa_L(1-\tau_\pi(z))
		=u\sum_{z\in\mu_{\ell^2}\setminus\{1\}}\kappa_L(1-z)
		=u\,\kappa_L(\ell^2).
	\end{equation*}
	If $u\ne1$, write $u-1=\ell^n v$ with $n\ge0$ and $v\in\mathbb Z_\ell^\times$.
	Then $\ell^n\kappa_L(\ell^2)=0$, so $(\ell^2)^{\ell^n}$ lies in $\ker\kappa_L$.
	This is impossible since every element of $\ker\kappa_L$ is a root of unity.
	Thus $u=1$.

	The equality $\tau_\pi(z)=z^u$ now shows that $\tau_\pi$ fixes $\mu_{\ell^2}$ pointwise.
	For $z\in D_{V_1}(L)\setminus(\mu_{\ell^2}\cup\{\infty\})$, the Kummer identity~\eqref{eq:normalized-cusp-kummer} gives $(\zeta-\tau_\pi(z))/(\zeta-z)\in\ker\kappa_L$ for every $\zeta\in\mu_{\ell^2}$.
	Under an embedding $L\hookrightarrow\mathbb C$, these ratios have absolute value $1$, so each $\zeta$ is equidistant from $z$ and $\tau_\pi(z)$.
	Since $\mu_{\ell^2}$ contains three distinct points on the unit circle, which are noncollinear, we obtain $\tau_\pi(z)=z$.
	For each $a\in D_1(L)$ and any $z\in D_{V_1}(L)$ above $a$, the cusp diagram~\eqref{eq:cusp-cover-square} gives $\tau(a)=\pi(\tau_\pi(z))=\pi(z)=a$ in the chosen coordinates.

	The coordinate identification therefore restricts to an isomorphism $\alpha_L:X_{1,L}\xrightarrow{\sim}X_{2,L}$ inducing $\tau$.
	Since $u=1$ and the cusp classes generate the geometric abelianization, $(\alpha_L)_*=\Phi_\Delta^{\ab}$ on this group.
	Every Galois conjugate of $\alpha_L$ induces $\tau$, and an isomorphism of projective lines is determined by its values on three points.
	Thus $\alpha_L$ descends to the unique $k$-isomorphism $\alpha:X_1\xrightarrow{\sim}X_2$ inducing $\tau$.
	Now $(\alpha_*^{-1}\Phi)_\Delta^{\ab}=\mathrm{id}$, so Proposition~\ref{pell:abelian-faithfulness} gives $[\Phi]=[\alpha_*]$.
	This proves surjectivity.
	Injectivity follows from the same uniqueness, since Corollary~\ref{cor:cusp-bijection}(1) determines $\tau$ from $[\Phi]$.
\end{proof}

Recall that a profinite group is slim if every open subgroup has trivial center.
Theorem~\ref{pell:main} gives the following metabelian analogue of \cite[Lemma~5.5]{MR4979230}, where Minamide and Tsujimura prove the slimness of the outer automorphism groups of nonabelian free pro-$\Sigma$ groups.

\begin{corollary}\label{cor:out-meta-slim}
	Let $\ell$ be a prime and let $F$ be a free pro-$\ell$ group of finite rank $d\ge2$.
	Then $\operatorname{Out}(F^{\mathrm{meta}})$ is slim.
\end{corollary}
\begin{proof}
	Let $U$ be an open subgroup of $\operatorname{Out}(F^{\mathrm{meta}})$ and let $\phi\in\operatorname{Out}(F^{\mathrm{meta}})$ centralize $U$.
	Choose a set $D\subset\mathbb P^1(\mathbb Q)$ of $d+1$ points, put $X=\mathbb P^1_{\mathbb Q}\setminus D$, and identify $\Delta_X^\ell$ with $F$.
	Write $\rho_X:G_{\mathbb Q}\to\operatorname{Out}(F^{\mathrm{meta}})$ for the outer Galois action.
	Choose a finite extension $L/\mathbb Q$ such that $\rho_X(G_L)\subset U$.
	Since $F^{\mathrm{meta}}$ is center-free by Proposition~\ref{thm:centerfree}, the fiber-product description in \cite[Lemma~1.6]{MR5118515} identifies $\phi$ with a $G_L$-automorphism of $\Pi_{X_L}^{(\mathrm{meta},\ell)}$ modulo geometric inner automorphisms.
	Theorem~\ref{pell:main} therefore gives $\alpha\in\Aut_L(X_L)$ inducing $\phi$.

	Elementary matrices and diagonal unit matrices lift to automorphisms of $F$, so the natural homomorphism
	\begin{equation*}
		\operatorname{Out}(F^{\mathrm{meta}})
		\longrightarrow\Aut(F^{\ab})
		\cong\operatorname{GL}_d(\mathbb Z_\ell)
	\end{equation*}
	is surjective.
	Thus the image of $U$ is open, and the automorphism $\phi^{\ab}$ induced on $F^{\ab}$ centralizes an open subgroup of $\operatorname{GL}_d(\mathbb Z_\ell)$.
	Commuting with the elementary matrices sufficiently close to the identity shows that $\phi^{\ab}$ is scalar.
	By the exact sequence~\eqref{eq:boundary-tate}, the inertia lines at the $d+1\ge3$ cusps are pairwise distinct.
	The scalar action fixes each of these lines, so $\alpha$ fixes every cusp.
	An automorphism of $\mathbb P^1_L$ fixing three points is the identity, hence $\alpha=1$ and $\phi=1$.
	Thus every open subgroup of $\operatorname{Out}(F^{\mathrm{meta}})$ has trivial centralizer, which proves the assertion.
\end{proof}

\section*{Acknowledgments}
The author is deeply grateful to Professor Akio Tamagawa for his many helpful suggestions.
He pointed out that using the quotients $\Pi_X^{(\AbAb{\Sigma})}$ eliminates the need for the good reduction criterion in \cite[Theorem~3.8]{MR4745885} and allows substantial improvements to the results of the author's thesis \cite{YamaguchiThesis}.
This paper could not have been completed without this observation.

\section*{Use of generative AI}
The author used generative AI as an aid in writing the English text of this paper.
The results in Sections~\ref{sec:peripheral} and~\ref{pell:section} are based on the author's thesis \cite{YamaguchiMastersThesis}, and the author also used generative AI to obtain suggestions for improving them.

\printbibliography
\end{document}